\pdfoutput=1
\RequirePackage{fix-cm}
\documentclass[ijoc,nonblindrev]{oo}
\usepackage{flafter}
\usepackage{placeins}
\OneAndAHalfSpacedXII
\usepackage{natbib}
\bibpunct[, ]{(}{)}{,}{a}{}{,}
\def\bibfont{\small}

\def\BIBand{and}
\newcommand{\urlprefix}{}

\usepackage{type1cm}
\usepackage[utf8]{inputenc}
\usepackage{mathtools,booktabs,multirow}
\usepackage{longtable,float,enumitem,subfigure}
\usepackage{tikz}
\usetikzlibrary{patterns,shapes.arrows,arrows,arrows.meta,shapes.geometric,positioning}
\usepackage{xcolor}
\usepackage[ruled,vlined]{algorithm2e}
\usepackage[colorlinks=true,linkcolor=blue,citecolor=blue,urlcolor=blue,filecolor=blue,hypertexnames=false]{hyperref}
\expandafter\def\expandafter\UrlBreaks\expandafter{\UrlBreaks\do\-\do\.}

\TheoremsNumberedThrough
\EquationsNumberedThrough
\newcolumntype{L}[1]{>{\raggedright\arraybackslash}m{#1}}
\newcolumntype{C}[1]{>{\centering\arraybackslash}m{#1}}
\newcolumntype{R}[1]{>{\raggedleft\arraybackslash}m{#1}}
\newcommand{\Graph}{G}
\newcommand{\nodeSet}{\mathcal{V}}
\newcommand{\edgeSet}{\mathcal{L}}
\newcommand{\ScenarioSet}{\Xi}
\newcommand{\edge}{\ell}
\newcommand{\waveSet}{\Omega}
\newcommand{\wavelength}{\omega}
\newcommand{\xirand}{\boldsymbol{\xi}}
\newcommand{\xival}{\xi}
\def \DnewSAA {r^{(s,d)}(\xival)}
\def \SD {\mathcal{SD}}
\def \nodefunc {\delta}
\def \link {x_{\edge,\wavelength}^{(s,d)}}
\def \R {\mathbb{R}}
\def \Z {\mathbb{Z}}
\def \P {\mathbb{P}}
\def \Q {\mathcal{Q}}
\newcommand{\cF}{\mathcal{F}}
\def \cuts {\Gamma(\xival)}
\newcommand{\BSE}{\begin{subequations}}
\newcommand{\ESE}{\end{subequations}}
\newcommand{\wavelengthchoicenonuniform}{U_{\edge, \omega}}
\newcommand{\xirandd}{\xi}
\def \satisfiedccpu {z_{\xirandd}}
\def \thresholdccp {\epsilon}
\def \thresholdccpdemand {p}
\newcommand{\slack}{\lambda}
\allowdisplaybreaks
\newcommand{\wdccp}{\textsf{WD-CCP}}
\newcommand{\uwdccp}{\textsf{UWD-CCP}}
\newcommand{\saaip}{\textsf{SAA-IP}}
\newcommand{\saalp}{\textsf{SAA-LP}}
\newcommand{\usaalp}{\textsf{U-SAA-LP}}
\newcommand{\countmp}{\textsf{Count-MP}}
\newcommand{\phaseiimp}{\textsf{PhaseII-MP}}
\newcommand{\construct}{\textnormal{\textsc{Construct}}}
\newcommand{\greedy}{\textnormal{\textsc{Greedy}}}
\renewcommand{\ABSfont}{\normalsize}
\ARTICLERULE{}
\begin{document}
\RUNAUTHOR{Xue, Bodur, and Daryalal}
\RUNTITLE{Chance-Constrained Wavelength Dimensioning of WDM Networks}
\TITLE{A Two-Stage Chance-Constrained Programming Approach
to Wavelength Dimensioning of WDM Networks}
\ARTICLEAUTHORS{
\AUTHOR{Haoyuan Xue}
	\AFF{Department of Mechanical and Industrial Engineering, University of Toronto, Toronto, Ontario M5S 3G8, Canada, \EMAIL{hxue@mie.utoronto.ca}}
\AUTHOR{Merve Bodur\thanks{Corresponding author.}}
	\AFF{School of Mathematics and Maxwell Institute for Mathematical Sciences, University of Edinburgh, Edinburgh, UK, \EMAIL{merve.bodur@ed.ac.uk}}
\AUTHOR{Maryam Daryalal}
	\AFF{Department of Decision Sciences, HEC Montr\'{e}al, Montr\'{e}al, Qu\'{e}bec H3T 2A7, Canada, \EMAIL{maryam.daryalal@hec.ca}}
}
\ABSTRACT{
Wavelength dimensioning is a core resource-allocation problem in wavelength-division multiplexed (WDM) optical backbone networks.
Moving beyond deterministic traffic and uniform provisioning, we formulate a two-stage chance-constrained mixed-integer program.
First-stage decisions choose a non-uniform wavelength structure on each link, with service reliability enforced by a joint chance constraint on the blocking rate.
In recourse, a routing and wavelength assignment (RWA) model determines whether each scenario meets the blocking target, enabling a network-level reliability assessment.
To overcome the combinatorial complexity and wavelength symmetry of the sample average approximation, we develop a theoretically grounded two-phase branch-and-cut algorithm.
To decouple capacity placement from wavelength continuity, Phase~I solves a pooled capacity relaxation for tight lower bounds, while Phase~II leverages the resulting feasibility cuts across scenarios to guide wavelength-compatible design construction and accelerate convergence.
On instances from real topologies, our method delivers high service quality with markedly less capacity: on average, non-uniform designs save over $20\%$ versus uniform provisioning, flexible RWA recourse saves over $15\%$ versus shortest-path routing, and chance constraints cut capacity by more than $7\%$ relative to a conservative single-scenario baseline.
Sensitivity analyses quantify trade-offs among reliability, capacity cost, and key  
parameters.
}
\HISTORY{}

\maketitle
\section{Introduction}\label{sec:intro}

Telecommunication networks form the backbone of modern communication infrastructure, supporting high-bandwidth applications from cloud computing to video streaming. As traffic volumes surge, network operators rely on optical networking and wavelength-division multiplexing (WDM), which transmits multiple independent signals concurrently over a single optical fiber on distinct wavelengths with minimal interference. Each wavelength functions as a dedicated pipeline for serving connection requests.

This capability gives rise to a strategic planning challenge---\emph{wavelength dimensioning} (WD). This core resource-allocation problem involves determining which wavelengths from a candidate optical grid to install on each fiber link to meet service requirements at minimum cost. The decision entails a fundamental economic trade-off between capital expenditure on optical resources and operational quality of service (QoS), measured by the blocking rate---the fraction of connection requests the network cannot serve. Uncertainty in the volume and spatial distribution of future traffic compounds this trade-off.

The WD literature relies on simplifying assumptions that limit practical relevance. Deterministic models assume a static demand matrix, whereas analytical dynamic-traffic studies compress spatial variability into steady-state intensities to approximate per-connection blocking. Many models also impose \emph{uniform dimensioning}, installing the same wavelength set on every link---reducing planning to a single network-wide count---which can leave capacity unused on lightly loaded links under uneven traffic. Routing is often restricted to predefined paths (e.g., shortest paths), curbing operational flexibility under congestion.

We address these limitations by proposing a two-stage chance-constrained mixed-integer program (\wdccp{}) for non-uniform WD under traffic uncertainty, alongside a uniform benchmark (\uwdccp{}). Our model captures (i)~non-uniform per-link wavelength structures, selecting a tailored set of wavelengths on each link; (ii)~service reliability via a joint chance constraint limiting the probability that the network's blocking rate exceeds a prescribed threshold; and (iii)~explicit routing and wavelength assignment (RWA) recourse that, for each traffic realization, determines whether the installed wavelengths can serve the required fraction of requests, providing a network-level operational assessment that reflects topology and resource conflicts.

Approximating \wdccp{} via sample average approximation (SAA) yields a large-scale mixed-integer program coupling binary link-wavelength installations to scenario RWA subproblems. Motivated by evidence on the tightness of RWA linear-programming (LP) relaxations,
we relax routing integrality during strategic optimization and evaluate candidate designs out of sample via exact integer RWA. Even under continuous recourse, solving the SAA directly is challenging due to scale, scenario coupling, and wavelength symmetry. Because wavelengths are interchangeable, relaxing installation integrality lets fractional capacity split equally across them; standard symmetry breaking (e.g., ordering wavelengths by total usage) is trivially satisfied by such solutions, leaving the relaxation weak.

To overcome these challenges, we develop a theoretically grounded two-phase branch-and-cut framework that decouples capacity placement from wavelength compatibility. Phase~I pools wavelengths into integer channel counts per link, eliminating wavelength symmetry and yielding a strong lower bound and feasibility cuts in the link counts. Phase~II uses both to tighten the wavelength-specific master problem, reuses the cuts’ link coefficients across scenarios to guide warm-start construction, and refines incumbents during the search. Both phases generate feasibility cuts from compact LPs that aggregate flows by origin or destination.

The main contributions of this paper are as follows:
\begin{itemize}[leftmargin=1em,nosep]
    \item We introduce a two-stage chance-constrained programming framework for non-uniform WD under traffic uncertainty---to our knowledge, the first to address this more practical and granular problem of optimizing  
link-specific wavelength structures. Departing from uniform, full-conversion, and fixed-route paradigms, our model enforces network-wide reliability via a joint blocking chance constraint with explicit operational RWA recourse. We establish strict cost separations among dimensioning models (Example~\ref{ex:four-link}) and derive an exact quantile reduction for the uniform counterpart of our SAA relaxation (Proposition~\ref{prop:hierarchy}).
    \item We establish structural properties of the problem and develop a two-phase branch-and-cut methodology that exploits these properties to deliver tight lower bounds and high-quality designs. Specifically, we prove a fractional wavelength-collapse result explaining why disaggregated relaxations remain weak under interchangeable wavelengths and justifying a symmetry-free link-count relaxation in Phase~I (Theorem~\ref{thm:wavelength-collapse}), and derive an exact shortest-path characterization allowing Phase~I cut coefficients to be reused across scenarios to guide wavelength-compatible design construction in Phase~II (Theorem~\ref{thm:metric-transfer}), complemented by capacity-repair, flow-aggregation, cut-geometry, and monotonicity results (Propositions~\ref{prop:capacity-repair}--\ref{prop:commodity-aggregation}, \ref{prop:seriality-sandwich}--\ref{prop:failure-budget}). More broadly, these pooling and cut-reuse principles may extend to chance-constrained network design with interchangeable discrete resources.
    \item We quantify the practical value of an integrated stochastic, non-uniform approach to WD through an extensive computational study on real backbone topologies. In separate comparisons, we establish capacity savings from non-uniform dimensioning ($20.9\%$ on average versus uniform provisioning at comparable mean test reliability), flexible RWA recourse ($15.25\%$ on average versus shortest-path routing), and chance-constrained planning ($7.2\%$--$17.6\%$ versus a conservative single-scenario baseline). Sensitivity analyses reveal cost-reliability trade-offs and capacity reallocation under spatially concentrated traffic, while controlled ablations highlight the strength of Phase~I bounds and the contribution of each tested algorithmic component to reducing the mean optimality gap.
\end{itemize}

Next, Section~\ref{sec:literature_review} reviews related literature, Section~\ref{sec:prob-descript} formulates \wdccp{} and \uwdccp{}, Section~\ref{sec:sol} develops the structural properties and two-phase solution method, Section~\ref{sec:test} presents our numerical study, and Section~\ref{sec:conclusion} provides concluding remarks.

\section{Literature review}\label{sec:literature_review}

We review WD studies and closely related work on chance-constrained network design. Table~\ref{tab:literaturesummary} compares selected studies along key modeling and methodological dimensions.

\begin{table}[htbp]
\centering
\renewcommand{\arraystretch}{0.7}
\caption{Summary of related papers on wavelength dimensioning.}\label{tab:literaturesummary}
\resizebox{0.9\linewidth}{!}{%
\begin{tabular}{@{}lllllll@{}}
\toprule
Study & Traffic & Dimensioning & Routing & QoS & QoS & Solution \\
 & Type & Strategy & Method & Metric & Evaluation & Method \\
\midrule
\citet{static1} & Static & Non-uniform & Restricted & Demand satisfaction & Deterministic & ILP, Heur \\*[0.05cm]
\citet{static2} & Static & Uniform per fiber & Restricted & Demand satisfaction & Deterministic & ILP, Heur \\*[0.05cm]
\citet{koster2007routing} & Static & Uniform per fiber & Restricted & Blocked lightpaths & Deterministic & ILP-based Heur \\
\midrule
\citet{vallejos2007fast} & Dynamic & ``Non-uniform'' & Fixed & Per-connection & Approx.\ via link & Heur \\
 & & & & blocking probability & blocking independence & \\*[0.05cm]
\citet{Vallejos2009} & Dynamic & ``Non-uniform'' & Restricted & Per-connection & Approx.\ via link & ILP \\
 & & & & blocking probability & blocking independence & \\*[0.05cm]
\citet{dyn1} & Dynamic & ``Non-uniform'' & Fixed & Per-connection & Approx.\ via link & ILP \\
 & & & & blocking probability & blocking independence & \\*[0.05cm]
\citet{VALLEJOS2014217} & Dynamic & ``Non-uniform'' & Optimize & Per-connection & Approx.\ via link & Heur \\
 & & & (ex-ante) & blocking probability & blocking independence & \\*[0.05cm]
\citet{sl2} & Dynamic & Uniform & Fixed & Per-connection & Approx.\ considering & Enum \\
 & & & & blocking probability & blocking dependency & \\*[0.05cm]
\citet{JARA2020100540} & Dynamic & ``Non-uniform'' & Fixed & Per-connection & Approx.\ considering & Heur, \\
 & & \& Uniform & & blocking probability & blocking dependency & Enum \\
\midrule
\citet{static3}$^*$ & Static & Arc bandwidth & Optimize & Network-flow & Joint CC & ILP, \\
 & & & (ex-ante) & feasibility & (finite support given) & B\&C \\*[0.05cm]
\citet{sl3} & Dynamic & ``Non-uniform'' & Optimize & Per-link flow & Individual CCs & ILP \\
 & & & (ex-ante) & feasibility & (SAA+IS) & \\*[0.05cm]
Our work & Dynamic & Non-uniform & Optimize & Network-wide & Joint CC & Two-phase \\
 & & \& Uniform & (recourse) & blocking rate & (SAA) & B\&C \\
\midrule
\multicolumn{7}{@{}l@{}}{\small\begin{tabular}[c]{@{}l@{}}
Restricted: Choose paths from a pre-computed subset \\
``Non-uniform'': Decide on link capacities, i.e., the number of wavelengths per link, not on the set of wavelengths \\
ILP: Integer linear programming, Heur: Heuristic, Enum: Enumeration, B\&C: Branch-and-cut method \\
Approx.: Approximation, CC: Chance constraint, SAA: Sample average approximation, IS: Importance sampling \\
$^*$Studies a different problem, the design of fixed broadband wireless networks with static demand but stochastic bandwidth efficiency
\end{tabular}} \\
\bottomrule
\end{tabular}%
}
\end{table}

{\bf Deterministic planning under static traffic.}
Early WD studies assume \emph{static traffic}, deriving capacity requirements by provisioning lightpaths at minimum cost over preselected routes (e.g., $k$-shortest paths) for a fixed traffic matrix. 
\citet{static1} and \citet{static2} optimize primary and 
spare capacity for survivability. 
The former plan link- and wavelength-specific channel capacities, whereas the latter choose the number of fibers per link, each carrying a fixed wavelength set. \citet{koster2007routing} use a two-step integer-programming-based heuristic for routing, fiber dimensioning, and wavelength assignment, but some routed lightpaths may remain unassigned.

{\bf Analytical models under dynamic traffic.} 
A second stream studies \emph{dynamic traffic}, using ON-OFF processes to model connection arrivals and departures and analytical loss formulas to evaluate QoS. Assuming full nodal wavelength conversion to eliminate cross-link wavelength coupling, \citet{vallejos2007fast, Vallejos2009}, \citet{dyn1}, and \citet{VALLEJOS2014217} size per-link channel counts for fixed, restricted, or ex-ante heuristic routes by combining link-blocking estimates under an independent-link approximation, thereby ignoring mesh correlations. 
For converter-free networks with fixed routing and First-Fit assignment, \citet{sl2, JARA2020100540} evaluate single-wavelength Markovian loss layers via Kelly's reduced-load approximation.
Both studies equip each link with the lowest-indexed wavelengths in a common order, a restriction that can strictly raise installation cost in our two-stage setting (Example~\ref{ex:four-link}). 
Across this stream, equilibrium-based formulas evaluate long-run blocking for specified traffic loads, fixed or ex-ante routes preclude operational adaptation to congestion, and per-connection loss bounds address individual service levels without directly controlling network-wide reliability.

{\bf WDM planning under traffic uncertainty.}
Traffic uncertainty has also been addressed through scenario-weighted provisioning regret~\citep{kennington2003robust} and robust capacity upgrades~\citep{aparicio2012robust}. \citet{acevedo2011dimensioning} limit the time-weighted average of network blocking across traffic periods rather than the probability of meeting a service target in a random traffic snapshot.

{\bf Chance-constrained network design models.}
In a different application setting, \citet{static3} design fixed broadband wireless networks with deterministic traffic and uncertain link capacities due to stochastic bandwidth efficiency. \citet{sl3} combine importance sampling with SAA for rare-event chance constraints, illustrating their approach through WDM dimensioning on ring networks under independent ON-OFF traffic and full wavelength conversion. Both models determine routing ex ante and impose capacity-feasibility chance constraints, jointly and per link, respectively. Neither directly controls network-wide blocking. Closer in two-stage structure, \citet{wouda2024feasibility} choose which fixed-capacity arcs to open under uncertain commodity demand and use continuous-flow recourse to test whether all realized demand can be served. Our model selects link-specific wavelength subsets and uses integer RWA recourse to test whether the network-wide blocking target can be met.

\section{Problem definition and formulation}\label{sec:prob-descript}

At its core, WD is a two-stage planning problem for WDM networks. In the first stage, the planner chooses, link by link, which wavelengths to install---a capital-planning decision that determines the physical capacity available to the network. In future operations, the operator selects routes and wavelengths to accommodate as many connection requests as the network topology and installed wavelength structure allow, with service quality measured by the resulting blocking rate. 
Because future traffic is uncertain when the wavelength structure is chosen, capacity well placed for one demand pattern may be excessive on some links and insufficient on others under a different pattern. The \emph{WD problem} therefore seeks a cost-effective design that keeps the blocking rate acceptably low with high probability.

We formulate this planning problem as a two-stage chance-constrained optimization model. Table~\ref{tab:notation} summarizes the primary notation. The physical network is represented by a directed graph $\Graph=(\nodeSet,\edgeSet)$ with node set $\nodeSet$ and fiber link set $\edgeSet$. Given a candidate optical grid $\waveSet=\{1,\ldots,|\waveSet|\}$, the first-stage design $U\in\mathcal U:=\{0,1\}^{\edgeSet\times\waveSet}$ has $\wavelengthchoicenonuniform=1$ if and only if wavelength $\wavelength$ is installed on link $\edge$. This allows \emph{non-uniform dimensioning}, where both the number and the choice of wavelengths may vary by link. The total installed capacity is the number of equipped link-wavelength pairs, $c(U)=\sum_{\edge\in\edgeSet}\sum_{\wavelength\in\waveSet}U_{\edge,\wavelength}$.

\begin{table}[t]
\centering\footnotesize
\renewcommand{\arraystretch}{0.95}
\caption{Primary notation for the wavelength-dimensioning model and sampled formulations.}\label{tab:notation}
\begin{tabular}{@{}ll@{}}
\toprule
\textit{Sets:} $\Graph=(\nodeSet,\edgeSet)$,\ $\nodefunc^+(v),\nodefunc^-(v)$ & Directed fiber graph ($\nodeSet$: nodes, $\edgeSet$: links); links leaving and entering $v\in\nodeSet$ \\
$\waveSet=\{1,\ldots,|\waveSet|\}$,\ $\ScenarioSet$,\ $\SD(\xival)$ & Candidate wavelengths ($|\waveSet|\ge 1$); SAA sample; active pairs $(s,d)$ ($s\ne d$) in $\xival$ \\
\midrule
\textit{Parameters:} $\DnewSAA$,\ $N(\xival)$ & Request count for $(s,d)\in\SD(\xival)$; total requests $N(\xival)=\sum_{(s,d)\in\SD(\xival)}\DnewSAA$ \\
$\thresholdccpdemand\in[0,1)$,\ $H_{\xival}$;\ $\thresholdccp\in[0,1)$,\ $K$ & Blocking tolerance and target $H_{\xival}=\lceil(1-\thresholdccpdemand)N(\xival)\rceil$; risk level and $K=\lfloor\thresholdccp|\ScenarioSet|\rfloor$ \\
\midrule
\textit{Variables:} $\wavelengthchoicenonuniform\in\{0,1\}$,\ $y_{\edge}\in\Z_+$ & Installation of $\wavelength\in\waveSet$ on $\edge\in\edgeSet$; pooled link channel count in Phase~I \\
$\link\in\{0,1\}$,\ $\slack\ge 0$,\ $\satisfiedccpu\in\{0,1\}$ & Lightpath indicator for $(s,d)$ on $(\edge,\wavelength)$; request shortfall; discard indicator \\
\bottomrule
\end{tabular}
\end{table}

Traffic uncertainty is represented by a random vector $\xirand$. Each realization (traffic snapshot) $\xival$ specifies a set of active source-destination pairs $\SD(\xival)\subseteq\{(s,d)\in\nodeSet\times\nodeSet:s\ne d\}$ and their corresponding positive integer request counts $\DnewSAA$, totaling $N(\xival)=\sum_{(s,d)\in\SD(\xival)}\DnewSAA$ requests. Given blocking tolerance $\thresholdccpdemand\in[0,1)$, a \emph{service failure} occurs if the installed design cannot serve at least $H_{\xival}=\lceil(1-\thresholdccpdemand)N(\xival)\rceil$ requests.

For a fixed wavelength structure $U$ and realization $\xival$, the RWA problem selects which requests to accept and assigns each a \emph{lightpath}---a directed route using the same installed wavelength on every link (\emph{wavelength continuity}, \citealp{469957}). Each link-wavelength pair can carry at most one lightpath (\emph{wavelength conflict}). Let $\Q^{\mathrm{IP}}(U,\xival)$, formally defined in~\eqref{eq:QIP}, denote the minimum shortfall in served requests below $H_{\xival}$ under a valid lightpath assignment, so that $\Q^{\mathrm{IP}}(U,\xival)=0$ if and only if the blocking target is met. Given maximum allowed failure probability $\thresholdccp\in[0,1)$, the two-stage chance-constrained model is
\begin{equation}\label{eq:master}
    (\wdccp)\qquad \min_{U\in\mathcal U}\;\Bigl\{c(U):\ \P_{\xirand}\!\left\{\Q^{\mathrm{IP}}(U,\xirand)=0\right\}\ge 1-\thresholdccp\Bigr\},
\end{equation}
which minimizes total installed capacity while requiring the prescribed blocking target to be attainable with probability at least $1-\thresholdccp$.

We first isolate the flow constraints common to the definition of $\Q^{\mathrm{IP}}(U,\xival)$ and the continuous subproblems of Section~\ref{sec:sol}. For realization $\xival$, capacities $\bar U\in\R_+^{\edgeSet\times\waveSet}$, and service target $\bar h\in\R$, let $\mathcal X_{\xival}(\bar U,\bar h)$ denote the set of wavelength-indexed flows $x=(x_{\edge,\wavelength}^{(s,d)})$ satisfying
\BSE\label{eq:subproblem}
\begin{alignat}{3}
        & \sum_{(s,d)\in\SD(\xival)} x_{\edge,\wavelength}^{(s,d)} \le \bar U_{\edge,\wavelength}
        & \edge\in\edgeSet,\ \wavelength\in\waveSet, \label{eq:conflict} \\
        & \sum_{\edge\in\nodefunc^+(v)}x_{\edge,\wavelength}^{(s,d)} -\sum_{\edge\in\nodefunc^-(v)}x_{\edge,\wavelength}^{(s,d)}=0 \qquad
        & (s,d)\in\SD(\xival),\ v\in\nodeSet\setminus\{s,d\},\ \wavelength\in\waveSet, \label{eq:flow_balance} \\
        & \sum_{\edge\in\nodefunc^-(s)}x_{\edge,\wavelength}^{(s,d)}=\sum_{\edge\in\nodefunc^+(d)}x_{\edge,\wavelength}^{(s,d)}=0
        & (s,d)\in\SD(\xival),\ \wavelength\in\waveSet, \label{eq:no_source_sink_flow} \\
         & \sum_{\wavelength\in\waveSet}\sum_{\edge\in\nodefunc^+(s)}x_{\edge,\wavelength}^{(s,d)} \le \DnewSAA
        & (s,d)\in\SD(\xival), \label{eq:demand} \\
        & \sum_{(s,d)\in\SD(\xival)}\sum_{\wavelength\in\waveSet}\sum_{\edge\in\nodefunc^+(s)}x_{\edge,\wavelength}^{(s,d)} \ge \bar h .
        && \label{eq:service}
\end{alignat}
\ESE
For a binary design $U\in\mathcal U$, the exact integer recourse shortfall is
\begin{equation}\label{eq:QIP}
    \Q^{\mathrm{IP}}(U,\xival):=\min\Bigl\{\slack\ge0:\ \exists\,x\in\mathcal X_{\xival}(U,H_{\xival}-\slack)\cap\{0,1\}^{\edgeSet\times\waveSet\times\SD(\xival)}\Bigr\}.
\end{equation}
Here, $x_{\edge,\wavelength}^{(s,d)}$ indicates whether a lightpath for pair $(s,d)$ uses link $\edge$ on wavelength $\wavelength$. Constraints~\eqref{eq:conflict} enforce channel availability and wavelength conflict. Constraints~\eqref{eq:flow_balance} enforce wavelength continuity by conserving flow separately for each pair and wavelength at intermediate nodes, while~\eqref{eq:no_source_sink_flow} prohibit flow into the source or out of the destination. Any cycle on intermediate nodes can be removed without changing the number of served requests. Constraints~\eqref{eq:demand} cap accepted requests per pair at realized demand, and~\eqref{eq:service} imposes the service target. In~\eqref{eq:QIP}, we set $\bar h=H_{\xival}-\slack$ and minimize the shortfall $\slack$. Since $(x,\slack)=(0,H_{\xival})$ is always feasible, $0\leq\Q^{\mathrm{IP}}(U,\xival)\leq H_{\xival}$. Thus, $\Q^{\mathrm{IP}}(U,\xival)=0$ certifies that the blocking target is attainable under realization $\xival$, and $\Q^{\mathrm{IP}}(U,\xival) > 0$ indicates a service failure. This criterion defines the service event in~\eqref{eq:master} and underlies out-of-sample reliability evaluation.

\paragraph{Uniform-dimensioning benchmark.}
To quantify the value of link-specific provisioning, we consider a restricted benchmark (\uwdccp{}) requiring every link to carry the same wavelength set. In~\eqref{eq:master}, this means $U_{\edge,\wavelength}=W_{\wavelength}$ for every link $\edge$ and wavelength $\wavelength$, where $W_{\wavelength}\in\{0,1\}$ indicates whether wavelength $\wavelength$ is installed network-wide.

\section{Structural properties and two-phase solution method}\label{sec:sol}

We approximate \wdccp{} via SAA, relaxing routing integrality during optimization and reserving exact integer RWA for out-of-sample evaluation (Section~\ref{sec:sol1}). Our two-phase branch-and-cut method exploits the fundamental distinction between capacity placement and wavelength compatibility. Investment depends only on how many wavelengths are installed per link, whereas feasibility also depends on which ones. We show that wavelength symmetry has implications beyond the multiplicity of equivalent solutions, preventing the LP relaxation from capturing any additional cost of wavelength continuity (Section~\ref{sec:strength}). This motivates first relaxing wavelength continuity and working with link counts alone, thereby eliminating wavelength symmetry without weakening the LP bound.

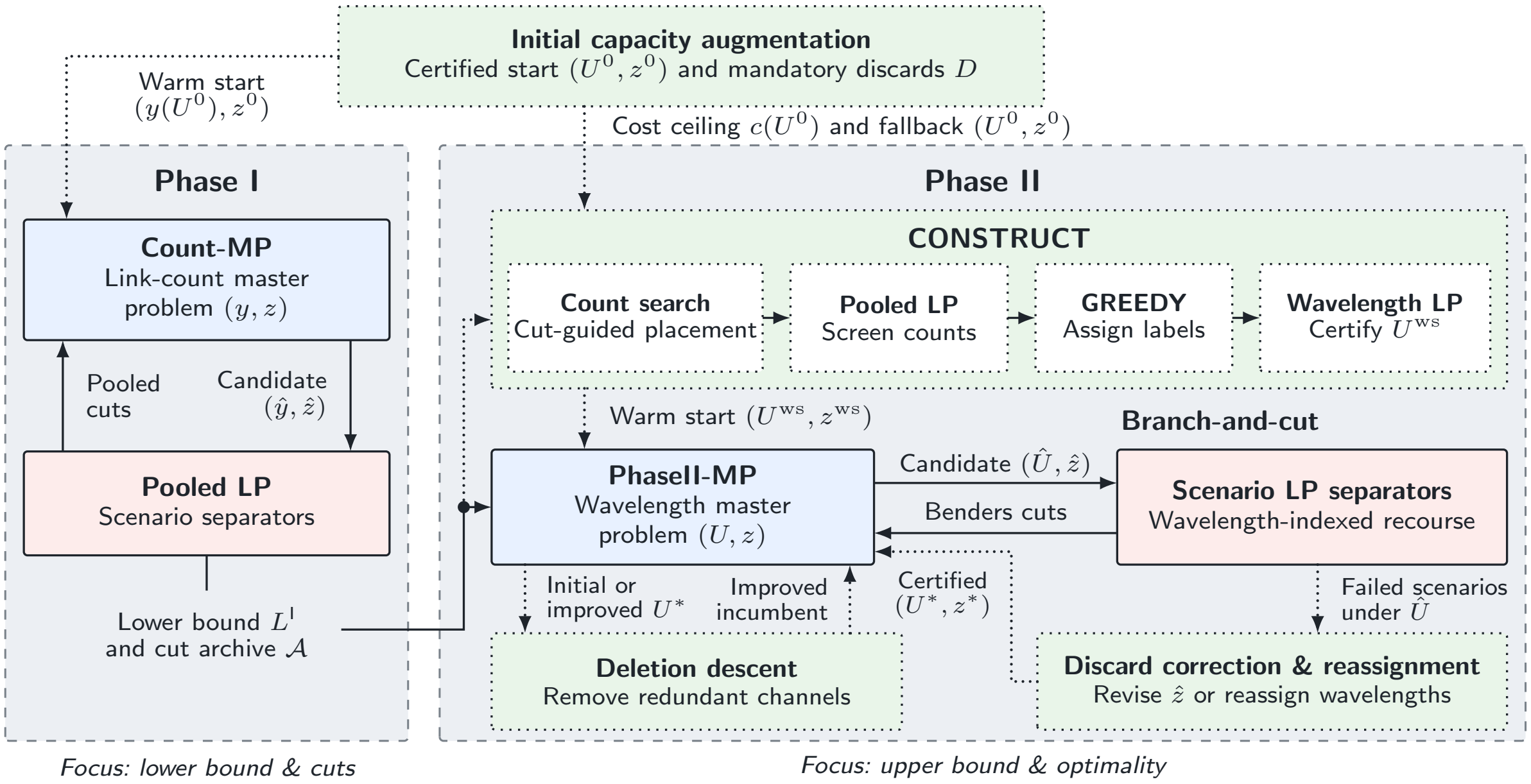
\begin{figure}[t]
\centering
{%
\linespread{1.0}\selectfont%
\definecolor{ink}{HTML}{1E242B}%
\definecolor{panelborder}{HTML}{7A828A}%
\definecolor{panelbg}{HTML}{ECEFF3}
\definecolor{bluebox}{HTML}{E8F1FF}%
\definecolor{pinkbox}{HTML}{FDECEB}%
\definecolor{greenbox}{HTML}{E9F5E9}%
\resizebox{0.95\linewidth}{!}{%
\begin{tikzpicture}[
  x=1cm, y=1cm,
  font=\sffamily\fontsize{7.7}{8.0}\selectfont,
  text=ink,
  panel/.style={draw=panelborder, fill=panelbg, line width=0.6pt, dashed, rounded corners=1.2pt},
  box/.style={draw=ink, line width=0.65pt, rounded corners=1.1pt},
  arr/.style={-{Latex[length=5.26pt,width=4.01pt]}, draw=ink, line width=0.65pt},
  heurarr/.style={-{Latex[length=5.26pt,width=4.01pt]}, draw=ink, line width=0.85pt, dash pattern=on 0.01pt off 2.2pt, line cap=round},
  heurline/.style={draw=ink, line width=0.85pt, dash pattern=on 0.01pt off 2.2pt, line cap=round},
  lbl/.style={font=\sffamily\fontsize{7.7}{8.0}\selectfont, align=center, inner sep=1pt},
  plbl/.style={font=\sffamily\fontsize{7.6}{7.9}\selectfont, align=center, inner sep=1pt},
  cbox/.style={font=\sffamily\fontsize{7.7}{8.1}\selectfont, align=center, inner sep=1pt},
  sm/.style={font=\sffamily\fontsize{7.4}{7.6}\selectfont, align=center, inner sep=1pt},
]

\draw[panel] (0.06,-7.98) rectangle (4.40,-1.56);
\draw[panel] (4.74,-7.98) rectangle (16.44,-1.56);
\node[font=\sffamily\bfseries\fontsize{9.5}{10.5}\selectfont] at (2.23,-1.94) {Phase~I};
\node[font=\sffamily\bfseries\fontsize{9.5}{10.5}\selectfont] at (10.59,-1.94) {Phase~II};
\node[font=\sffamily\itshape\fontsize{7.6}{7.9}\selectfont, align=center, inner sep=1pt] at (2.23,-8.26) {Focus: lower bound \& cuts};
\node[font=\sffamily\itshape\fontsize{7.6}{7.9}\selectfont, align=center, inner sep=1pt] at (10.59,-8.26) {Focus: upper bound \& optimality};

\draw[box, dotted, fill=greenbox] (3.65,-1.14) rectangle (11.25,-0.06);
\node[font=\sffamily\fontsize{7.8}{8.9}\selectfont, align=center, inner sep=1pt] at (7.45,-0.60) {%
  {\bfseries\fontsize{8.3}{8.9}\selectfont Initial capacity augmentation}\\
  Certified start $(U^0,z^0)$ and mandatory discards $D$%
};

\draw[heurarr] (3.65,-0.60) -| (0.72,-2.36);
\node[lbl] at (2.18,-1.04) {Warm start\\$(y(U^0),z^0)$};
\draw[heurarr] (6.30,-1.14) -- (6.30,-2.26);
\node[lbl, anchor=west, align=left] at (6.55,-1.35) {Cost ceiling $c(U^0)$ and fallback $(U^0,z^0)$};

\draw[box, fill=bluebox] (0.26,-3.66) rectangle (4.20,-2.36);
\node[font=\sffamily\fontsize{7.8}{9.0}\selectfont, align=center, inner sep=1pt] at (2.23,-3.01) {%
  {\bfseries\fontsize{8.4}{9.0}\selectfont Count-MP}\\
  Link-count master\\
  problem $(y,z)$%
};

\draw[box, fill=pinkbox] (0.26,-5.98) rectangle (4.20,-4.86);
\node[font=\sffamily\fontsize{7.8}{9.0}\selectfont, align=center, inner sep=1pt] at (2.23,-5.42) {%
  {\bfseries\fontsize{8.4}{9.0}\selectfont Pooled LP}\\
  Scenario separators%
};

\draw[arr] (0.68,-4.86) -- (0.68,-3.66);
\node[plbl, anchor=west, align=left] at (0.89,-4.26) {Pooled\\cuts};
\draw[arr] (3.78,-3.66) -- (3.78,-4.86);
\node[plbl, anchor=east, align=right] at (3.57,-4.26) {Candidate\\$(\hat{y},\hat{z})$};

\draw[draw=ink, line width=0.65pt] (2.23,-5.98) -- (2.23,-6.36);
\node[cbox] at (2.23,-6.80) {Lower bound $L^{\text{I}}$\\and cut archive $\mathcal{A}$};

\draw[draw=ink, line width=0.65pt] (3.68,-6.78) -| (5.00,-5.46);
\draw[arr] (5.00,-5.46) -- (5.30,-5.46);
\fill[ink] (5.00,-5.46) circle (1.85pt);
\draw[heurline] (5.00,-5.46) -- (5.00,-3.44);
\draw[heurarr] (5.00,-3.44) -- (5.30,-3.44);

\draw[box, dotted, fill=greenbox] (5.30,-4.18) rectangle (16.24,-2.26);
\node[font=\sffamily\bfseries\fontsize{8.6}{9.6}\selectfont] at (10.77,-2.56) {CONSTRUCT};

\draw[box, dotted, fill=white] (5.48,-4.00) rectangle (8.22,-2.84);
\node[cbox] at (6.85,-3.42) {{\bfseries Count search}\\Cut-guided placement};

\draw[box, dotted, fill=white] (8.52,-4.00) rectangle (10.86,-2.84);
\node[cbox] at (9.69,-3.42) {{\bfseries Pooled LP}\\Screen counts};

\draw[box, dotted, fill=white] (11.16,-4.00) rectangle (13.28,-2.84);
\node[cbox] at (12.22,-3.42) {{\bfseries GREEDY}\\Assign labels};

\draw[box, dotted, fill=white] (13.58,-4.00) rectangle (16.06,-2.84);
\node[cbox] at (14.82,-3.42) {{\bfseries Wavelength LP}\\Certify $U^{\mathrm{ws}}$};

\draw[arr] (8.22,-3.42) -- (8.52,-3.42);
\draw[arr] (10.86,-3.42) -- (11.16,-3.42);
\draw[arr] (13.28,-3.42) -- (13.58,-3.42);

\draw[heurarr] (6.30,-4.18) -- (6.30,-4.84);
\node[lbl, anchor=west, align=left] at (6.53,-4.50) {Warm start $(U^{\mathrm{ws}},z^{\mathrm{ws}})$};
\node[font=\sffamily\bfseries\fontsize{8.6}{9.6}\selectfont] at (13.15,-4.52) {Branch-and-cut};

\draw[box, fill=bluebox] (5.30,-6.08) rectangle (9.42,-4.84);
\node[font=\sffamily\fontsize{7.8}{9.0}\selectfont, align=center, inner sep=1pt] at (7.36,-5.46) {%
  {\bfseries\fontsize{8.4}{9.0}\selectfont PhaseII-MP}\\
  Wavelength master\\
  problem $(U,z)$%
};

\draw[box, fill=pinkbox] (12.04,-6.08) rectangle (16.24,-4.84);
\node[font=\sffamily\fontsize{7.8}{8.9}\selectfont, align=center, inner sep=1pt] at (14.14,-5.46) {%
  {\bfseries\fontsize{8.2}{8.9}\selectfont Scenario LP separators}\\
  Wavelength-indexed recourse%
};

\draw[arr] (9.42,-5.20) -- (12.04,-5.20);
\node[lbl] at (10.73,-4.98) {Candidate $(\hat{U},\hat{z})$};
\draw[arr] (12.04,-5.74) -- (9.42,-5.74);
\node[lbl] at (10.73,-5.50) {Benders cuts};

\draw[box, dotted, fill=greenbox] (5.30,-7.86) rectangle (9.72,-6.82);
\node[font=\sffamily\fontsize{7.6}{8.6}\selectfont, align=center, inner sep=1pt] at (7.51,-7.34) {%
  {\bfseries\fontsize{8.1}{8.6}\selectfont Deletion descent}\\
  Remove redundant channels%
};

\draw[heurarr] (5.66,-6.08) -- (5.66,-6.82);
\node[sm, anchor=west, align=left] at (5.85,-6.45) {Initial or\\improved $U^*$};
\draw[heurarr] (9.16,-6.82) -- (9.16,-6.08);
\node[sm, anchor=east, align=right] at (8.97,-6.45) {Improved\\incumbent};

\draw[box, dotted, fill=greenbox] (11.18,-7.86) rectangle (16.24,-6.82);
\node[font=\sffamily\fontsize{7.6}{8.6}\selectfont, align=center, inner sep=1pt] at (13.71,-7.34) {%
  {\bfseries\fontsize{8.1}{8.6}\selectfont Discard correction \& reassignment}\\
  Revise $\hat z$ or reassign wavelengths%
};

\draw[heurarr] (14.20,-6.08) -- (14.20,-6.82);
\node[sm, anchor=west, align=left] at (14.41,-6.45) {Failed scenarios\\under $\hat U$};
\draw[heurarr] (11.18,-7.34) -- (10.90,-7.34) |- (9.42,-5.94);
\node[sm] at (10.16,-6.41) {Certified\\$(U^*,z^*)$};

\end{tikzpicture}%
}%
}\space{}
\caption{Two-phase branch-and-cut framework. The master problems (blue) select scenarios to discard and propose link counts (Phase~I) or wavelength installations (Phase~II). Scenario LPs (pink) test service and generate a feasibility cut for each retained scenario that fails. Dotted green boxes denote heuristics.}\label{fig:framework}
\end{figure}

Figure~\ref{fig:framework} illustrates our framework. To handle the many scenarios coupled by a common design, we decompose each phase into a master problem and scenario-specific RWA subproblems (Section~\ref{sec:scenario-separation}). Capacity augmentation yields a feasible solution whose link counts and discarded scenarios initialize Phase~I. Pooling channels on each link yields a smaller master problem in which we enforce integer link counts and binary discard decisions to strengthen the lower bound (Section~\ref{sec:sol2}). Phase~II restores wavelength continuity. Its wavelength-indexed master problem inherits the Phase~I bound and feasibility cuts. Our heuristics likewise exploit the distinction between capacity placement and wavelength compatibility to construct a warm start using Phase~I cuts (Section~\ref{sec:construct}) and improve incumbents during the search (Section~\ref{sec:sol3}). All proofs are provided in Appendix~\ref{app:proofs}.

\subsection{The sampled problem and wavelength pooling}\label{sec:sol1}\label{sec:link-capacities}

Given an i.i.d.\ sample $\ScenarioSet$ of realizations of $\xirand$, the empirical counterpart of~\eqref{eq:master} allows us to discard at most $K=\lfloor\thresholdccp|\ScenarioSet|\rfloor$ scenarios~\citep{luedtke2008sample}. Let $z_{\xival}=1$ if scenario $\xival$ is discarded and $0$ otherwise. The resulting model \saaip{} is $\nu^{\mathrm{SAA\text{-}IP}}:=\min_{U\in\mathcal U,\,z\in{\{0,1\}}^{\ScenarioSet}}\{c(U):\sum_{\xival\in\ScenarioSet}z_{\xival}\le K,\ \Q^{\mathrm{IP}}(U,\xival)=0\ \forall\,\xival\text{ with }z_{\xival}=0\}$.

Even for a fixed design $U$ and a single scenario $\xival$, testing whether $\Q^{\mathrm{IP}}(U,\xival)=0$ is $\mathcal{NP}$-complete: with one wavelength, $U=\mathbf1$, $\thresholdccpdemand=0$, and two unit-demand pairs, this amounts to finding two arc-disjoint directed paths connecting the respective pairs~\citep{fortune1980directed}. Motivated by the empirical tightness of RWA LP relaxations~\citep{jaumard2007ilp,christodoulopoulos2010offline,strwa}, we relax \emph{only} routing integrality; Remark~\ref{rem:single-endpoint} examines when this relaxation is exact for a fixed design. Let $\cF_{\xival}=\{U\in\mathcal U:\exists\,x\ge0,\ x\in\mathcal X_{\xival}(U,H_{\xival})\}$ denote the set of designs meeting the service target under continuous routing, where~\eqref{eq:conflict} implies $x\le\mathbf1$. We solve
\begin{equation}\label{eq:abstract-saa}
    (\saalp) \quad
    \nu^{\mathrm{SAA\text{-}LP}} := \min_{U\in\mathcal U,\,z\in{\{0,1\}}^{\ScenarioSet}}
    \Bigl\{c(U):\ \sum_{\xival\in\ScenarioSet}z_{\xival}\le K,\ 
    U\in\cF_{\xival}\ \forall\,\xival\text{ with }z_{\xival}=0\Bigr\}.
\end{equation}

The link counts $y_{\edge}(U):=\sum_{\wavelength\in\waveSet}U_{\edge,\wavelength}$ determine the cost $c(U)=\sum_{\edge\in\edgeSet}y_{\edge}(U)$. This suggests simplifying~\eqref{eq:abstract-saa} by pooling channels on each link and retaining only their counts.

For any link capacity vector $y\in\R_+^{\edgeSet}$, let $\mathcal X_{\xival}^{\mathrm{pool}}(y,\bar h)$ collect the nonnegative \emph{pooled flows} $\bar x$ satisfying~\eqref{eq:subproblem} with $y_{\edge}$ replacing $\bar U_{\edge,\wavelength}$ and wavelength indices and sums omitted.\footnote{In an auxiliary subproblem for stochastic RWA, \citet{strwa} pool residual link capacities while retaining wavelength-indexed flows. Here, we pool both capacities and flows.} Given a design $U$, summing flows over wavelengths in~\eqref{eq:conflict}--\eqref{eq:no_source_sink_flow} gives a pooled flow $\bar x_{\edge}^{(s,d)}=\sum_{\wavelength\in\waveSet}x_{\edge,\wavelength}^{(s,d)}$ under $y(U)$, preserving deliveries in~\eqref{eq:demand}--\eqref{eq:service}. Pooling thus provides a lower bound on the required investment, motivating its use in Phase~I.

\paragraph{Uniform dimensioning.}
Under continuous routing, pooling is \emph{exact} for uniform dimensioning. A common permutation of wavelengths on all links and lightpaths preserves service and may yield many equivalent designs. In the uniform restriction of~\eqref{eq:abstract-saa}, \usaalp{}, this symmetry allows us to install the first $n=\sum_{\wavelength\in\waveSet}W_{\wavelength}$ wavelengths on every link. Conversely, we can split any pooled flow under $n\mathbf1$ equally among $n>0$ common wavelengths~\citep{469957}. Setting $x_{\edge,\wavelength}^{(s,d)}=\bar x_{\edge}^{(s,d)}/n$ on each installed wavelength and zero otherwise preserves balance and service within unit channel capacities.

We thus derive an exact \emph{quantile rule} for \usaalp{}. We solve one LP per scenario, $n_{\xival}^{\mathrm{LP}}:=\min\{n\ge0:\mathcal X_{\xival}^{\mathrm{pool}}(n\mathbf1,H_{\xival})\ne\emptyset\}$, taking infeasible optima as $+\infty$ throughout. We sort the wavelength requirements $n_{\xival}^{\min}:=\lceil n_{\xival}^{\mathrm{LP}}\rceil$ as $n_{(1)}^{\min}\le\cdots\le n_{(|\ScenarioSet|)}^{\min}$ and discard the $K$ largest.

\begin{proposition}[Uniform dimensioning]\label{prop:hierarchy}
With $n_{(0)}^{\min}=0$, the optimal cost of \usaalp{} is $\nu^{\mathrm{uni\text{-}LP}}=|\edgeSet|\,n_{(|\ScenarioSet|-K)}^{\min}$ if $n_{(|\ScenarioSet|-K)}^{\min}\le|\waveSet|$, and $+\infty$ otherwise.
\end{proposition}

\paragraph{Non-uniform dimensioning.}
When counts vary by link, pooled capacities may suffice in every retained scenario yet admit no common wavelength design. Pooling allows wavelength changes at intermediate nodes (\emph{full wavelength conversion}), thereby relaxing wavelength continuity. With $\cF_{\xival}^{\mathrm{pool}}=\{y\ge0:\mathcal X_{\xival}^{\mathrm{pool}}(y,H_{\xival})\ne\emptyset\}$, the \emph{link-count relaxation} of \saalp{} is
\begin{equation}\label{eq:count-master}
    \nu^{\mathrm{pool}}:=
    \min_{\substack{y\in{\{0,\ldots,|\waveSet|\}}^{\edgeSet}\\ z\in{\{0,1\}}^{\ScenarioSet}}}
    \Bigl\{\sum_{\edge\in\edgeSet}y_{\edge}:\ \sum_{\xival\in\ScenarioSet}z_{\xival}\le K,\quad
    y\in\cF_{\xival}^{\mathrm{pool}}\ \ \forall\,\xival\text{ with }z_{\xival}=0\Bigr\}.
\end{equation}
Given a feasible $(y,z)$ in~\eqref{eq:count-master}, we must still determine which wavelengths to install on each link. The uniform case suggests installing the first $y_{\edge}$ wavelengths. With unequal counts, however, this choice may fail even when another assignment is feasible. The First-Fit models of Section~\ref{sec:literature_review} impose this \emph{prefix restriction} $U_{\edge,1}\ge\cdots\ge U_{\edge,|\waveSet|}$, yielding nested wavelength sets. Conversely, any nested family admits a common prefix ordering by listing wavelengths as they first appear in successively larger sets, then appending unused labels.

Thus, for fixed link counts and discarded scenarios, pooled feasibility is necessary for a compatible design to exist, whereas feasibility under the prefix restriction is sufficient. Since uniform designs admit a prefix ordering, the prefix optimum $\nu^{\mathrm{prefix}}$ satisfies
\[
\nu^{\mathrm{pool}}\le\nu^{\mathrm{SAA\text{-}LP}}\le\nu^{\mathrm{prefix}}\le\nu^{\mathrm{uni\text{-}LP}}.
\]
The first two gaps quantify the respective costs of wavelength continuity and nesting, and Example~\ref{ex:four-link} shows that all three inequalities can be strict simultaneously, even with unique routes. 
Proposition~\ref{prop:integer-comparisons} gives related comparisons involving integer routing. 

\begin{example}\label{ex:four-link}
Consider two wavelengths and links $\edge_i=(s_i,v_0)$, $i=1,2,3$, feeding $\edge_4=(v_0,d)$. In scenario $\xival_{ij}$, $1\le i<j\le3$, $s_i$ and $s_j$ each require one connection to $d$ ($\thresholdccpdemand=K=0$).

Full conversion requires one channel per incoming link and two on $\edge_4$, giving $y=(1,1,1,2)$ at cost 5. With these counts, each scenario separately admits a wavelength-continuous design. Since every pair of incoming links is active together in some scenario, a common design would require three distinct wavelengths to avoid conflicts on $\edge_4$.

Adding a channel to $\edge_1$ and assigning distinct wavelengths to $\edge_2$ and $\edge_3$ yields an optimal design $U^{\text{A}}$. Source $s_1$ uses wavelength~$2$ in $\xival_{12}$ and wavelength~$1$ in $\xival_{13}$, while $s_2$ and $s_3$ use distinct wavelengths in $\xival_{23}$. The nonnested wavelength sets on $\edge_2$ and $\edge_3$ preclude a common prefix ordering. Applying the prefix rule to its counts gives $U^{\text{B}}$, infeasible in $\xival_{23}$.
\[
\scalebox{0.90}{\renewcommand{\arraystretch}{0.85}$\begin{array}{l@{\qquad}cccc@{\qquad}c@{\hspace{2\arraycolsep}\hspace{1.5em}}l}
\text{Design} & \edge_1 & \edge_2 & \edge_3 & \edge_4 & \text{Cost} & \text{Service}\\ \midrule
 U^{\text{A}} & \{1,2\} & \{1\} & \{2\} & \{1,2\} & 6 & \text{All scenarios}\\
 U^{\text{B}} & \{1,2\} & \{1\} & \{1\} & \{1,2\} & 6 & \text{Fails in }\xival_{23}\\
 U^{\text{prefix}} & \{1,2\} & \{1,2\} & \{1\} & \{1,2\} & 7 & \text{All scenarios}\\
 U^{\text{uniform}} & \{1,2\} & \{1,2\} & \{1,2\} & \{1,2\} & 8 & \text{All scenarios}
\end{array}$}
\]

Under the prefix restriction, any two single-channel incoming links would conflict on wavelength~$1$. At least two incoming links thus need both wavelengths, raising the optimum to 7. Hence the prefix restriction can exclude all optima and is not a valid symmetry-breaking rule. Uniform dimensioning costs 8 since $\edge_4$ requires both wavelengths. \hfill \Halmos{}
\end{example}

\subsection{The strength of the link-count relaxation}\label{sec:strength}

Although pooling can strictly underestimate the required investment, we show that the LP relaxations of~\eqref{eq:abstract-saa} and~\eqref{eq:count-master} yield the same bound. We relax the integrality of $U$ in~\eqref{eq:abstract-saa}, $y$ in~\eqref{eq:count-master}, and $z$ in both. To accommodate fractional scenario discards, we multiply both the request bounds $\DnewSAA$ and the service target $H_{\xival}$ in~\eqref{eq:demand}--\eqref{eq:service} and their pooled counterparts by $1-z_{\xival}$. This can yield tighter bounds than scaling the service target alone.

As in Section~\ref{sec:sol1}, pooling maps each feasible solution $(U,z)$ of the wavelength-indexed LP to a feasible solution $(y(U),z)$ of the pooled LP\@. In Theorem~\ref{thm:wavelength-collapse}, we establish the converse by exploiting wavelength symmetry to split \emph{capacity} as well as flow equally across wavelengths, extending the argument for uniform dimensioning~\citep{469957,jaumard2007ilp} to arbitrary link counts. Both mappings preserve cost and discard decisions, so the bounds coincide even with binary discard decisions.

\begin{theorem}[Fractional wavelength collapse]\label{thm:wavelength-collapse}
Fix $z\in{[0,1]}^{\ScenarioSet}$ and $0\le y\le|\waveSet|\mathbf1$. All scenarios admit pooled flows under $y$ meeting the scaled requirements if and only if they admit nonnegative wavelength-continuous flows under a common $0\le U\le\mathbf1$ with $y(U)=y$. In this case, one may take $U=U^{\mathrm{split}}(y)$, where $U^{\mathrm{split}}_{\edge,\wavelength}(y):=y_{\edge}/|\waveSet|$.
\end{theorem}

Theorem~\ref{thm:wavelength-collapse} shows that the LP relaxation of~\eqref{eq:abstract-saa} captures none of the additional cost of wavelength continuity. With fractional link counts and discard decisions, the bound can fall below even the optimum of the link-count relaxation~\eqref{eq:count-master}.

\paragraph{Strengthening the bound through integrality.}
In both LPs we can require integer link counts and binary $z$ while keeping $U$ continuous in~\eqref{eq:abstract-saa}. Since Theorem~\ref{thm:wavelength-collapse} holds for each fixed $(y,z)$, both yield the same strengthened bound. We therefore choose the more compact formulation~\eqref{eq:count-master} for Phase~I, eliminating wavelength symmetry and replacing $|\edgeSet||\waveSet|$ wavelength-indexed installation variables by $|\edgeSet|$ bounded integers.

\begingroup
\newenvironment{continuedexample}[1]{%
  \par\indent{\ExampleHeaderFont{}Example~\ref{#1} (continued).}\enspace\ignorespaces%
}{\unskip}
\begin{continuedexample}{ex:four-link}
With $K=1$, either integrality requirement alone raises the LP bound from $10/3$ to 5, the optimum of~\eqref{eq:abstract-saa}. The scaled request bounds and service target require $1-z_{\xival}$ units per active source, totaling $2\sum_{\xival}(1-z_{\xival})\ge4$ across scenarios. Since each incoming link occurs in two scenarios and $\edge_4$ in three, $2\sum_{i=1}^3 y_{\edge_i}\ge4$ and $3y_{\edge_4}\ge4$. Setting $z_{\xival}=1/3$ throughout and $y=(2,2,2,4)/3$ attains the bound of $10/3$.

Integer counts force $y\ge(1,1,1,2)$ since $y_{\edge_4}\ge\lceil4/3\rceil=2$ and omitting an incoming link requires two discards. Binary discard decisions imply the same bounds since any two retained scenarios involve all three sources and each requires two channels on $\edge_4$. Discarding $\xival_{23}$ and removing wavelength~1 from $\edge_1$ in $U^{\text{B}}$ attains 5 in~\eqref{eq:abstract-saa}. Thus, Phase~I closes the entire LP gap for $K=1$ but leaves a gap of one for $K=0$. \hfill  \Halmos{}
\end{continuedexample}\endgroup\hspace{0.5em plus 1pt minus 2pt}%

Since even optimal link counts in~\eqref{eq:count-master} may admit no compatible wavelength assignment, Phase~II restores wavelength continuity by optimizing capacity placement and wavelength assignment jointly.

\subsection{Scenario decomposition and feasibility cuts}\label{sec:scenario-separation}

In both phases, fixing capacities allows us to test routing feasibility independently across scenarios. Following \citet{ccp}, we therefore decompose~\eqref{eq:count-master} and~\eqref{eq:abstract-saa} into master problems in $(y,z)$ and $(U,z)$, respectively, and scenario LPs. At each integer candidate $(\hat y,\hat z)$ or $(\hat U,\hat z)$, we generate a feasibility cut for each retained scenario failing its service target.

\paragraph{Measuring infeasibility through capacity repair.}
Let $\Q^{\mathrm{LP}}(\hat U,\xival)$ be the minimum shortfall in~\eqref{eq:QIP} for $\hat U\ge0$ and continuous $x\ge0$. Serving one more request may require additional capacity on one link or along an entire route. We therefore generate cuts whose violation equals the cost of restoring service. Our \emph{capacity-repair LPs} minimize total additions to meet $H_{\xival}$ without installation limits, by link (Phase~I) or by link and wavelength (Phase~II):
\begin{align}
\theta^{\mathrm{pool}}(\hat y,\xival)&:=\min_{a\ge0}\Bigl\{\sum_{\edge\in\edgeSet}a_{\edge}:\ \hat y+a\in\cF_{\xival}^{\mathrm{pool}}\Bigr\},\label{eq:combined-separator}\\
\theta(\hat U,\xival)&:=\min_{t\ge0,\ x\ge0}\Bigl\{\sum_{\edge\in\edgeSet}\sum_{\wavelength\in\waveSet}t_{\edge,\wavelength}:\ x\in\mathcal X_{\xival}(\hat U+t,H_{\xival})\Bigr\}.\label{eq: Feasdecomsubrelax}
\end{align}
In either phase, the repair cost is finite if $H_{\xival}$ requests individually admit paths in $\Graph$ and becomes zero exactly when the given capacities permit service. We show that pooling never increases repair cost and derive tight bounds using request shortfall and route lengths.

\begin{proposition}[Capacity repair]\label{prop:capacity-repair}
For any scenario $\xival$ and $\hat U\ge0$, the following hold.
\begin{enumerate}[label={(\alph*)},leftmargin=1.7em,nosep]
    \item If $\hat U\le\mathbf1$ and $\hat y=y(\hat U)$, then $\theta^{\mathrm{pool}}(\hat y,\xival)=\theta(U^{\mathrm{split}}(\hat y),\xival)\le\theta(\hat U,\xival)$.
    \item Let $m$ be the smallest nonnegative hop limit under which at least $H_{\xival}$ requests individually admit paths in $\Graph$. If $m$ exists, then $\Q^{\mathrm{LP}}(\hat U,\xival)\le\theta(\hat U,\xival)\le m\Q^{\mathrm{LP}}(\hat U,\xival)$. For every integer $m\ge1$, each bound is attainable with unit shortfall.
\end{enumerate}
\end{proposition}

\paragraph{Grouping flows by source or destination.}
To accelerate repeated separation, we adapt commodity aggregation~\citep{jones1993multicommodity,kazemi2021partial} to our capacity-repair LPs. For RWA with unit link-wavelength capacities, \citet[Theorem~3]{jaumard2007ilp} show that source grouping preserves the maximum number of requests served in the LP relaxation. We extend this equivalence to arbitrary nonnegative capacities, showing that grouping by either endpoint preserves feasibility at every service target and hence both repair costs.

Let $\mathcal S_{\xival}$ and $\mathcal T_{\xival}$ denote the active sources and destinations. Consider source grouping in~\eqref{eq: Feasdecomsubrelax}. For each source $s\in\mathcal S_{\xival}$ and wavelength $\wavelength\in\waveSet$, $f^s_{\edge,\wavelength}$ denotes the total flow from $s$ on link $\edge$. Since we choose which requests to serve, we track deliveries $q_{\wavelength}^{(s,d)}$ separately for each $d$ with $(s,d)\in\SD(\xival)$. At $s$, $f^s_{\cdot,\wavelength}$ has zero inflow and total outflow $\sum_{d:(s,d)\in\SD(\xival)}q_{\wavelength}^{(s,d)}$. At each such destination $d$, inflow equals outflow plus $q_{\wavelength}^{(s,d)}$, allowing $d$ to forward flow to other destinations. Other nodes conserve flow.

Let $\mathcal X^{\mathrm{src}}_{\xival}(\bar U,\bar h)$ collect such nonnegative $(f,q)$ with shared capacities $\sum_{s\in\mathcal S_{\xival}}f^s_{\edge,\wavelength}\le\bar U_{\edge,\wavelength}$, pair bounds $\sum_{\wavelength\in\waveSet}q_{\wavelength}^{(s,d)}\le\DnewSAA$, and service requirement $\sum_{(s,d)\in\SD(\xival)}\sum_{\wavelength\in\waveSet}q_{\wavelength}^{(s,d)}\geq\bar h$. This yields the \emph{source-grouped repair cost} $\theta^{\mathrm{src}}(\hat U,\xival)$ (Appendix~\ref{app:grouped-separator}). Reversing links and pairs gives destination grouping.

\begin{proposition}[Equivalence under commodity grouping]\label{prop:commodity-aggregation}
For any $\xival$, $\bar U\ge0$, and $\bar h\ge0$, $\mathcal X_{\xival}(\bar U,\bar h)$ admits a nonnegative flow if and only if $\mathcal X^{\mathrm{src}}_{\xival}(\bar U,\bar h)\ne\emptyset$. Thus $\theta^{\mathrm{src}}(\hat U,\xival)=\theta(\hat U,\xival)$ for all $\hat U\ge0$, even for infinite costs. Both results hold for destination grouping.
\end{proposition}

The key to Proposition~\ref{prop:commodity-aggregation} is that decomposing grouped flows into paths recovers pair flows with the same deliveries and no greater channel loads. The result also applies to~\eqref{eq:combined-separator}, which pools both capacities and flows. In each scenario, we choose the smaller endpoint set (sources in ties) to minimize the number of flow variables. In~\eqref{eq:combined-separator}, this replaces $|\SD(\xival)||\edgeSet|$ pair flows by $\min\{|\mathcal S_{\xival}|,|\mathcal T_{\xival}|\}|\edgeSet|$ grouped flows and $|\SD(\xival)|$ deliveries, retaining $|\edgeSet|$ repair variables. These counts apply per wavelength in~\eqref{eq: Feasdecomsubrelax}.

\paragraph{Feasibility cuts.}
For a retained scenario $\xival$ with positive finite repair cost, consider an optimal dual solution of the corresponding grouped LP (see~\eqref{eq:source-separator}). Denote its capacity multipliers by $-h_{\edge}$ in Phase~I and $-\alpha_{\edge,\wavelength}$ in Phase~II\@. With corresponding request and service multipliers $\mu_{sd}\le0$ and $\kappa\ge0$, the respective intercepts $b,\beta$ equal $\sum_{(s,d)\in\SD(\xival)}\DnewSAA\mu_{sd}+H_{\xival}\kappa$. Unit repair costs imply $0\le h_{\edge},\alpha_{\edge,\wavelength}\le1$ by dual feasibility. Since capacities affect only right-hand sides, weak duality ensures a nonpositive dual objective whenever service is feasible. Following \citet{ccp}, we scale the intercepts by $1-z_{\xival}$ to deactivate the cuts for discarded scenarios, yielding the Phase~I and~II cuts, respectively,
\begin{align}
 h^\top y:=\sum_{\edge\in\edgeSet}h_{\edge}y_{\edge} &\ge (1-z_{\xival})b,\label{eq:aggregationcut}\\
 \alpha^\top U:=\sum_{\edge\in\edgeSet}\sum_{\wavelength\in\waveSet}\alpha_{\edge,\wavelength}U_{\edge,\wavelength} &\ge (1-z_{\xival})\beta.\label{eq:basiccut-z}
\end{align}
By strong duality, the violation at the generating candidate equals the repair cost, $b-h^\top\hat y=\theta^{\mathrm{pool}}(\hat y,\xival)>0$ in Phase~I and $\beta-\alpha^\top\hat U=\theta(\hat U,\xival)>0$ in Phase~II\@.

We further show that, for $z_{\xival}=0$, both repair LPs directly yield \emph{deepest cuts}~\citep{hosseini2024deepest}. Under the respective normalizations $\|h\|_\infty\le1$ and $\|\alpha\|_\infty\le1$,~\eqref{eq:aggregationcut} and~\eqref{eq:basiccut-z} maximize violation at $\hat y$ and $\hat U$ among all inequalities valid for the corresponding sets of nonnegative capacities permitting service. In each phase, this maximum equals the $\ell_1$-distance from the candidate to the corresponding set (Proposition~\ref{prop:seriality-sandwich}).

\paragraph{LP bounds with complete cut families.}
Unlike pooled cuts~\eqref{eq:aggregationcut}, wavelength-indexed cuts~\eqref{eq:basiccut-z} can distinguish designs with identical link counts. Nevertheless, we show that the LP relaxations in $(y,z)$ and $(U,z)$ with all feasibility cuts~\eqref{eq:aggregationcut} and~\eqref{eq:basiccut-z}, respectively, yield equal bounds (Corollary~\ref{cor:master-relaxations}). With fewer cuts or binary installations, the bounds may differ.

\subsection{Initial design and Phase~I}\label{sec:sol-augmentation}\label{sec:sol2}

\paragraph{Initial capacity augmentation heuristic.}
Starting from an empty design ($\hat U=0$), we add channels until at least $|\ScenarioSet|-K$ scenarios meet their service targets. The resulting solution provides a warm start for both phases. To guide additions to $\hat U$, we minimize the additional capacity needed for service using the grouped repair LP with unit channel limits $U=\hat U+t\le\mathbf1$, yielding the scenario score
\begin{equation}\label{eq:augmentation_score}
    \Delta_{\xival}(\hat{U}):=\min_{U}\left\{
        c(U)-c(\hat{U}):\ \hat{U}\le U\le\mathbf1,\quad
        \mathcal X^{\mathrm{src}}_{\xival}(U,H_{\xival})\ne\emptyset\right\}.
\end{equation}
Since $U$ is continuous, the score lower-bounds the additional installation cost to serve $\xival$ and vanishes exactly when $\hat U\in\cF_{\xival}$. Infeasibility of~\eqref{eq:augmentation_score} at $\hat U=0$ identifies scenarios that fail even at full installation. Since pooling is exact under uniform dimensioning (Section~\ref{sec:sol1}), both phases share the \emph{mandatory discards} $D=\{\xival:\mathbf1\notin\cF_{\xival}\}=\{\xival:n_{\xival}^{\min}>|\waveSet|\}$. If $|D|>K$, \saalp{} and \saaip{} are infeasible. Otherwise, $U=\mathbf1$ is feasible for \saalp{}.

Let $k=K-|D|$ denote the remaining discard budget. At each iteration, we rank scenarios outside $D$ by nonincreasing score, excluding those already verified as served. As in the uniform quantile rule, any feasible extension must serve at least one of the first $k+1$, so the $(k+1)^\text{st}$ score lower-bounds the additional cost. We target the $(k+1)^\text{st}$ scenario. We solve~\eqref{eq:augmentation_score} for this scenario with \emph{binary} $U$, update $\hat U$, and verify service. Additions preserve certificates. We repeat, updating scores and verifying service for scenarios with zero score. Once $|\ScenarioSet|-K$ scenarios pass, we discard the rest, yielding a feasible solution $(U^0,z^0)$.

\paragraph{Solving the link-count relaxation.}
We obtain the Phase~I master problem (\countmp{}) from~\eqref{eq:count-master} by omitting scenario feasibility constraints and fixing $z_{\xival}=1$ for $\xival\in D$. We warm-start \countmp{} with $(y(U^0),z^0)$ and, at each integer candidate, add~\eqref{eq:aggregationcut} lazily for each retained scenario with positive pooled repair cost.

Let $L^{\text{I}}$ denote the best lower bound on~\eqref{eq:count-master} at Phase~I termination. Phase~II inherits this bound, $L^{\text{I}}\le\nu^{\mathrm{pool}}\le\nu^{\mathrm{SAA\text{-}LP}}$, and the archive $\mathcal A$ of \countmp{} cuts $(h,b,\xival)$. Interpreting $0\le h_{\edge}\le1$ as link \emph{prices},~\eqref{eq:aggregationcut} requires capacity worth $h^\top y\ge b$ whenever $\xival$ is retained.

\subsection{Constructing a Phase~II warm start}\label{sec:construct}

Even optimal link counts under pooling may admit no feasible wavelength assignment (Example~\ref{ex:four-link}). Moreover, among equally costly feasible placements, Phase~I is indifferent to the number of scenarios that must be discarded. Yet fewer failures under pooling leave more room for wavelength conflicts. Our next heuristic, \construct{}, exploits Phase~I link prices to seek such placements and improve the initial warm start $(U^0,z^0)$. Starting at $c_{\min}=\lceil L^{\text{I}}\rceil$, we consider successively higher costs up to $c(U^0)-1$, screening link counts before assigning wavelengths and verifying service (Figure~\ref{fig:framework}).

\paragraph{Transferring link prices across scenarios.}
As scenarios may share critical links, we can reuse Phase~I prices $h$, recomputing only the threshold $b$ for each scenario. With $h\ge0$ as link lengths, routing one unit from $s$ to $d$ requires capacity worth at least the shortest-path distance $d_h(s,d)$ ($\infty$ if unreachable). For each scenario $\xival$, we form a list of $N(\xival)$ distances by including $d_h(s,d)$ $\DnewSAA$ times for each $(s,d)\in\SD(\xival)$. Since we may choose which requests to serve, the sum of the $H_{\xival}$ smallest distances, denoted by $B_{\xival}(h)$, provides a lower bound on the capacity value required for service. We thus use $B_{\xival}(h)$ as the threshold in~\eqref{eq:aggregationcut}. Building on metric inequalities~\citep{costa2009metric} and their use in strengthening scenario cuts~\citep{wouda2024feasibility}, we show that these thresholds characterize pooled repair exactly.

\begin{theorem}[Shortest-path characterization of pooled capacity repair]\label{thm:metric-transfer}\label{prop:physical-metric}
For every $\xival\in\ScenarioSet$ and $y\in\R_+^{\edgeSet}$, the following hold.
\begin{enumerate}[label={(\alph*)},leftmargin=1.7em,nosep]
    \item If $\theta^{\mathrm{pool}}(y,\xival)=0$, then $h^\top y\ge B_{\xival}(h)$ for every $h\in\R_+^{\edgeSet}$.
    \item If $\xival\notin D$, then $\theta^{\mathrm{pool}}(y,\xival)=\max_{h\in{[0,1]}^{\edgeSet}}\{B_{\xival}(h)-h^\top y\}$. Every optimal dual solution of the pooled repair LP at $(y,\xival)$ gives $b=B_{\xival}(h)$.
\end{enumerate}
\end{theorem}

\paragraph{Screening link counts.}
Given trial link counts $y$, we use Phase~I prices to detect unavoidable failures. Let $\mathcal H$ collect distinct nonzero price vectors in $\mathcal A$. All-pairs shortest paths computed once per $h$ yield all $B_{\xival}(h)$. Let $F^{\mathrm{met}}(y):=\{\xival\in\ScenarioSet:h^\top y<B_{\xival}(h)\text{ for some }h\in\mathcal H\}$. By Theorem~\ref{thm:metric-transfer}(a), a single such violation rules out service even under full wavelength conversion. Pooled LPs identify all such failures, $F^{\mathrm{pool}}(y):=D\cup\{\xival\notin D:\theta^{\mathrm{pool}}(y,\xival)>0\}$. Wavelength conflicts may enlarge the failure set $F(U):=\{\xival\in\ScenarioSet:U\notin\cF_{\xival}\}$ of design $U$. Thus, for $y=y(U)$, $F^{\mathrm{met}}(y)\subseteq F^{\mathrm{pool}}(y)\subseteq F(U)$. The \emph{metric screen} rejects $y$ without solving LPs if $|F^{\mathrm{met}}(y)|>K$. Since the archived prices may miss failures (Theorem~\ref{thm:metric-transfer}(b)), we subsequently check surviving counts using pooled LPs.

\paragraph{Channel additions and transfers.}
To leave room for wavelength conflicts, we seek placements minimizing $|F^{\mathrm{pool}}(y)|$ at each cost. Evaluating every move by pooled LPs would be expensive. We therefore minimize its lower bound $|F^{\mathrm{met}}(y)|$, breaking ties by the number of violations across $\ScenarioSet\times\mathcal H$. Starting uniformly at $y_{\edge}=\min\{|\waveSet|,\lfloor L^{\text{I}}/|\edgeSet|\rfloor\}$, we successively choose the best addition $y+e_j$ up to cost $c_{\min}$ ($e_j$ denotes the $j^\text{th}$ unit vector). At each fixed cost, we improve placement by repeating the best strictly improving transfer $y-e_i+e_j$ until none exists or we reach the transfer limit. Moves respect $0\le y_{\edge}\le|\waveSet|$ and update $h^\top y$ by $h_j$ or $h_j-h_i$ without solving any LPs.

\paragraph{Assigning wavelengths.}
For counts $y$ passing the metric screen, we solve pooled LPs for $\xival\notin D$. We proceed only if $y$ is \emph{feasible under pooling} ($|F^{\mathrm{pool}}(y)|\le K$), leaving $K-|F^{\mathrm{pool}}(y)|$ discards for wavelength conflicts. With cost fixed by $y$, we favor multiple wavelengths for frequent pairs to avoid conflicts and short routes to conserve channels. Let $\pi_{sd}$ denote the share of sample requests from $s$ to $d$, and $d_G(s,d)$ and $d_{\wavelength}(s,d;U)$ the minimum hop counts in $\Graph$ and on links carrying $\wavelength$, respectively ($\infty$ if unreachable). We score $U$ by
\begin{equation}\label{eq:greedy-score}
 \Phi(U):=\sum_{(s,d):\,\pi_{sd}>0}\pi_{sd}
    \sum_{\wavelength\in\waveSet:\,d_{\wavelength}(s,d;U)<\infty}
       2^{-\left(d_{\wavelength}(s,d;U)-d_G(s,d)\right)}.
\end{equation}
Each usable wavelength contributes $\pi_{sd}$ for a minimum-hop route, halved per extra hop.

To maximize $\Phi$, we develop a local search heuristic, \greedy{}, initialized by drawing $y_{\edge}$ distinct wavelengths uniformly per link. Each trial uniformly samples a link with $0<y_{\edge}<|\waveSet|$, then randomly swaps an installed and an absent wavelength, preserving $y$. We update both wavelengths' distances and accept swaps preserving or increasing $\Phi$. We return the first assignment attaining the best score, counting the initial one.

The score $\Phi$ ignores competition for channels. We thus verify service for $\xival\notin F^{\mathrm{pool}}(y)$ using an equivalent path-based \emph{wavelength LP} on installed channels (Appendix~\ref{app:method-details}). Once verified routings (\emph{witnesses}) meet $|\ScenarioSet|-K$ scenario targets, we discard the rest to obtain $(U^{\mathrm{ws}},z^{\mathrm{ws}})$. If either screen or certification fails, we add a channel and repeat. If $\mathcal H=\emptyset$ or no improvement is certified, $(U^{\mathrm{ws}},z^{\mathrm{ws}})=(U^0,z^0)$.

\subsection{Wavelength-indexed branch-and-cut in Phase~II}\label{sec:sol3}

With the warm start from Section~\ref{sec:construct}, we jointly optimize capacity placement and wavelength assignment. We obtain the initial master problem (\phaseiimp{}) from \saalp{}~\eqref{eq:abstract-saa} by omitting scenario feasibility constraints, fixing $z_{\xival}=1$ for $\xival\in D$, and imposing the Phase~I bound $c(U)\ge L^{\text{I}}$ and all archived cuts~\eqref{eq:aggregationcut} with $y=y(U)$. Algorithm~\ref{alg:final-method} summarizes the Phase~II callback.

\paragraph{Scenario separation and incumbent updates.}
An integer candidate $(\hat U,\hat z)$ is feasible exactly when $\hat z$ discards all scenarios in $F(\hat U)$. Otherwise, revising $\hat z$ alone suffices if $|F(\hat U)|\le K$. We thus solve grouped repair LPs for all $\xival\notin D$, including discarded scenarios, adding~\eqref{eq:basiccut-z} lazily for each retained failure. The incumbent $(U^*,z^*)$, initially $(U^{\mathrm{ws}},z^{\mathrm{ws}})$, costs $C=c(U^*)$. We update it whenever a cheaper candidate passes separation.

\paragraph{Deletion descent.}
We seek to improve $U^*$ by removing one channel at a time, allowing rerouting and revised discards without reassigning wavelengths. Time permitting, we run deletion descent at the first integer callback and thereafter only if $C$ has fallen since the last descent ended. Infeasible removals remain infeasible after further deletions (Proposition~\ref{prop:failure-budget}), so we try each channel at most once per descent.

Testing scenarios discarded by $z^*$ completes $F(U^*)$. For each untried deletion, we combine $F(U^*)$ with failures implied by the archived Phase~I cuts~\eqref{eq:aggregationcut} and try the one with the fewest known failures, rejecting it immediately if these exceed $K$. Otherwise, we reuse witnesses avoiding removed channels, even from rejected trials, and solve wavelength LPs as needed, rejecting the deletion if failures exceed $K$. Each certified deletion reduces $C$ by one and updates the incumbent and failure set.

\paragraph{Discard-set correction and wavelength reassignment.}
We reconsider the current rejected candidate if $c(\hat U)<C$. If $|F(\hat U)|\le K$, we adopt $\hat U$ and discard precisely its failures. Otherwise, reassignment at fixed counts may restore feasibility (Example~\ref{ex:four-link}). To avoid repeating the same search, we consider reassignment only when $y(\hat U)$ first occurs in branch-and-cut. Time permitting, we apply \greedy{} to counts feasible under pooling and adopt the resulting design once certified by wavelength LPs.

\paragraph{Bounds and termination.}
Let $L^{\text{II}}$ denote the best lower bound on \phaseiimp{} at Phase~II termination. Cut validity and incumbent certification give $L^{\text{I}}\le L^{\text{II}}\le\nu^{\mathrm{SAA\text{-}LP}}\le C$. Equality $L^{\text{II}}=C$ certifies optimality for \saalp{}. Appendix~\ref{app:method-details} provides our implementation details.

\section{Numerical experiments}\label{sec:test}

After describing our experimental setup and performance measures (Section~\ref{sec:experiment-setup}), we assess the performance of our two-phase algorithm and the contribution of its individual components (Section~\ref{sec:enhancement}). We then quantify the value of modeling traffic uncertainty, non-uniform wavelength dimensioning, and routing flexibility in planning (Sections~\ref{sec:vos}--\ref{sec:routing-study}). Finally, we examine how service requirements and traffic concentration affect investment, capacity placement, and out-of-sample reliability (Section~\ref{sec:traffic-concentration}).

\subsection{Experimental setup and performance measures}\label{sec:experiment-setup}

\paragraph{Networks and traffic.}
We use ABILENE, POLSKA, and ATLANTA, depicted in Figure~\ref{fig:network-topologies}, from SNDlib~\citep{sndlib}. By default, we draw $N\in\{30,40,50\}$ independent requests per scenario uniformly over ordered pairs of distinct nodes and require full service in at least $95\%$ of training scenarios ($\thresholdccp=0.05$, $\thresholdccpdemand=0$). We use five training samples per setting, with sample sizes ranging from $50$ to $1{,}000$ scenarios. The baseline palette size is the smallest $W=|\waveSet|\ge\lfloor N/10\rfloor$ that allows full service in every training scenario under continuous RWA when all $W$ wavelengths are installed on every link.

\paragraph{Computational protocol and reporting.}
We run the two-phase algorithm on SciNet's Trillium\footnote{\href{https://scinethpc.ca/trillium/}{Trillium system specifications}. SciNet is funded by the Canada Foundation for Innovation, the Government of Ontario, Ontario Research Fund-Research Excellence, and the University of Toronto.} with Gurobi~12.0.2 and one thread per solve. We allow $1{,}800$s for Phase~I optimization and $7{,}200$s for Phase~II, including setup, \construct{}, and callbacks. Total design time includes initial augmentation and Phase~I setup but excludes out-of-sample evaluation.
We report the relative optimality gap $(C-L^{\mathrm{II}})/C$ and capacity savings $(C_{\mathrm{ref}}-C)/C_{\mathrm{ref}}$ as percentages, where $C_{\mathrm{ref}}$ is the benchmark cost. A run is \emph{solved} if the gap is zero and \emph{unsolved} otherwise. By default, we average gaps and design times over all instances.

\paragraph{Out-of-sample reliability.}
Within each study, we use the same $2{,}000$ test scenarios per traffic distribution, drawn independently of training samples. Test reliability is the percentage of scenarios in which integer RWA meets $H_{\xival}$ under the given routing policy. We use $95\%$ confidence intervals for individual designs (Appendix~\ref{app:numerical-results}).

\subsection{Algorithmic performance}\label{sec:enhancement}

\paragraph{Effect of algorithmic components.}
On each of $45$ ABILENE instances with $50$, $100$, or $200$ training scenarios, we run the full algorithm (\textsf{Full}) and five variants from the same initial design $U^0$, each with $9{,}000$s for search (Table~\ref{tab:algorithm-performance}). \textsf{No Phase~I} devotes the full budget to Phase~II, omitting the Phase~I bound, cuts, and \construct{}. \textsf{Pair flows} differs from \textsf{Full} only by using pair-specific flows in both phases' separators. The other variants each make one change to \textsf{Full}, omitting \construct{}, wavelength reassignment, or deletion descent.

\begin{table}[htbp]
\centering\footnotesize
\caption{ABILENE results. Mean capacities and bounds (channels) and times for \textsf{Full}, mean gaps (\%) and solve counts (in parentheses) for all methods. Five samples per setting, 45 in All.}\label{tab:algorithm-performance}\label{tab:algorithm-components}
\setlength{\tabcolsep}{2.4pt}
\renewcommand{\arraystretch}{0.96}
\resizebox{\linewidth}{!}{%
\begin{tabular}{@{}rr rrrr rrr ccc ccc@{}}
\toprule
 & & \multicolumn{4}{c}{\textsf{Full} capacity and bound} & \multicolumn{3}{c}{\textsf{Full} time (s)} & \multicolumn{3}{c}{Method: gap (solved)} & \multicolumn{3}{c}{Phase~II heuristic omitted} \\
\cmidrule(lr){3-6}\cmidrule(lr){7-9}\cmidrule(lr){10-12}\cmidrule(lr){13-15}
$N$ & $|\ScenarioSet|$ & $c(U^0)$ & $c(U^{\mathrm{ws}})$ & $L^{\mathrm{I}}$ & $C$ & I & II & Total & \textsf{Full} & \textsf{No Phase~I} & \textsf{Pair flows} & Construction & Reassignment & Deletion \\
\midrule
30 & 50 & 149.4 & 147.8 & 137.2 & 141.6 & 2.0 & 4507 & 4515 & 2.98 (2) & 16.13 (1) & 2.57 (2) & 2.85 (2) & 3.26 (2) & 2.50 (3) \\
30 & 100 & 151.6 & 148.0 & 140.4 & 141.0 & 4.8 & 5883 & 5899 & 0.42 (3) & \hphantom{0}9.02 (0) & 0.29 (3) & 0.56 (4) & 0.82 (3) & 0.14 (4) \\
30 & 200 & 157.6 & 151.4 & 145.4 & 146.0 & 26.5 & 3810 & 3860 & 0.41 (3) & 20.19 (0) & 1.09 (1) & 1.21 (3) & 1.36 (1) & 0.96 (1) \\
40 & 50 & 181.2 & 180.2 & 168.6 & 170.2 & 2.6 & 3353 & 3366 & 0.92 (3) & 21.49 (1) & 0.24 (3) & 1.16 (2) & 2.08 (2) & 2.18 (2) \\
40 & 100 & 188.4 & 185.8 & 177.2 & 177.8 & 6.0 & 3676 & 3703 & 0.34 (3) & 20.46 (0) & 0.78 (1) & 0.34 (3) & 1.64 (3) & 0.22 (4) \\
40 & 200 & 195.4 & 187.2 & 182.6 & 183.8 & 46.1 & 3294 & 3382 & 0.66 (3) & 22.93 (0) & 0.87 (0) & 1.08 (2) & 1.08 (2) & 0.76 (2) \\
50 & 50 & 216.4 & 214.0 & 205.0 & 205.0 & 2.2 & 1094 & 1112 & 0.00 (5) & \hphantom{0}9.84 (1) & 0.87 (2) & 0.00 (5) & 0.00 (5) & 0.00 (5) \\
50 & 100 & 222.8 & 217.0 & 210.2 & 210.6 & 7.0 & 1931 & 1972 & 0.19 (4) & 12.20 (1) & 0.28 (2) & 0.48 (3) & 0.48 (3) & 0.19 (4) \\
50 & 200 & 225.4 & 218.2 & 213.4 & 213.8 & 52.4 & 3637 & 3756 & 0.19 (4) & 23.84 (0) & 0.28 (3) & 0.28 (4) & 0.56 (2) & 0.19 (3) \\
\midrule
\multicolumn{2}{l}{All} & 187.6 & 183.3 & 175.6 & 176.6 & 16.6 & 3465 & 3507 & 0.68 (30) & 17.34 (4) & 0.81 (17) & 0.88 (28) & 1.25 (23) & 0.79 (28) \\
\bottomrule
\end{tabular}}
\end{table}

Strong Phase~I bounds explain most of the reduction in mean gap from $17.34\%$ (\textsf{No Phase~I}) to $0.68\%$ (\textsf{Full}). Phase~I solved all $45$ link-count relaxations in $16.62$s on average. With the \textsf{No Phase~I} designs unchanged, these bounds alone reduced the mean gap to $1.97\%$. Throughout our computational study, $L^{\mathrm{II}}$ matched $L^{\mathrm{I}}$ whenever Phase~I was used. Thus, Phase~II narrowed gaps solely by improving incumbents, underscoring the value of primal heuristics.

Phase~I also facilitated the search for better designs. With the Phase~II start fixed at $U^0$, retaining the bound and cuts (\textsf{Full} without \construct{} versus \textsf{No Phase~I}) yielded cheaper designs on $33$ instances and costlier ones on three. Phase~I link prices proved especially valuable for capacity placement as sample size grew. In \textsf{Full}, \construct{}'s share of total channel savings from $U^0$ to $U^*$ rose from $16.6\%$ at $50$ scenarios to $62.1\%$ at $200$, where it improved all $15$ initial designs. The benefits persisted through branch-and-cut, with \construct{} reducing the mean final gap by $23.3\%$ overall and $51.1\%$ at $200$ scenarios.

Despite these gains, even the best warm start on each instance used at least two channels more than $L^{\mathrm{I}}$. Across variants, branch-and-cut closed this gap on $36$ instances. In each case, Phase~I had already identified the minimum investment cost, but it took the Phase~II search to find a wavelength-compatible design attaining it. 

In \textsf{Full}, branch-and-cut improved every warm start, with deletion descent and wavelength reassignment accounting for $84.3\%$ of the additional savings. Deletion descent yielded more frequent improvements and reduced the mean gap by $14.5\%$. Across its $182$ successful single-channel removals, the median capacity reduction was just $0.55\%$ network-wide but $14.3\%$ on the affected link. Reassignment nearly halved the mean gap ($45.9\%$ reduction). Simply changing wavelengths while preserving link counts turned rejected candidates into $10$ of the $30$ optimal designs. In nine of these cases, the link counts alone determined all $K$ discards, leaving no room for additional failures due to wavelength incompatibility.

Grouping flows accelerated the algorithm while preserving repair costs (Proposition~\ref{prop:commodity-aggregation}). In the LPs solved repeatedly in both phases, it more than halved the number of flow and delivery variables on all $45$ instances. Despite similar mean gaps, \textsf{Full} reduced mean design time by $34.7\%$ and solved $30$ instances compared with $17$ for \textsf{Pair flows}.

\paragraph{Pooling and integrality.}
By Theorem~\ref{thm:wavelength-collapse}, pooling preserves the LP relaxation bound of~\eqref{eq:abstract-saa}. We measure the gain from imposing integer link counts and binary discard decisions in the more compact formulation. On the Table~\ref{tab:algorithm-performance} instances, the mean gain was $13.68\%$, rising from $10.31\%$ at $50$ scenarios to $16.67\%$ at $200$ (Appendix~\ref{app:transfer-check}).

\paragraph{Cross-scenario transfer in capacity placement.}
Since scenarios may share critical links, \construct{} uses Phase~I prices from one scenario to identify capacity shortages in others (Section~\ref{sec:construct}). In \textsf{Full}, the metric screen rejected $171$ of the $183$ placements infeasible under pooling, saving $37.7\%$ of pooled LP checks (Appendix~\ref{app:transfer-check}). At fixed link counts, transfer revealed additional failures but led to no additional rejections.

Even without triggering rejection, additional failures can change which placement \construct{} favors. To isolate this benefit, we repeated the search without cross-scenario transfer in move selection. In $22$ of the $29$ instances where \construct{} improved $U^0$, every placement tested without transfer at or below the improved cost was infeasible even under pooling.
\begin{figure}[htbp]
\centering
\includegraphics[width=0.94\linewidth]{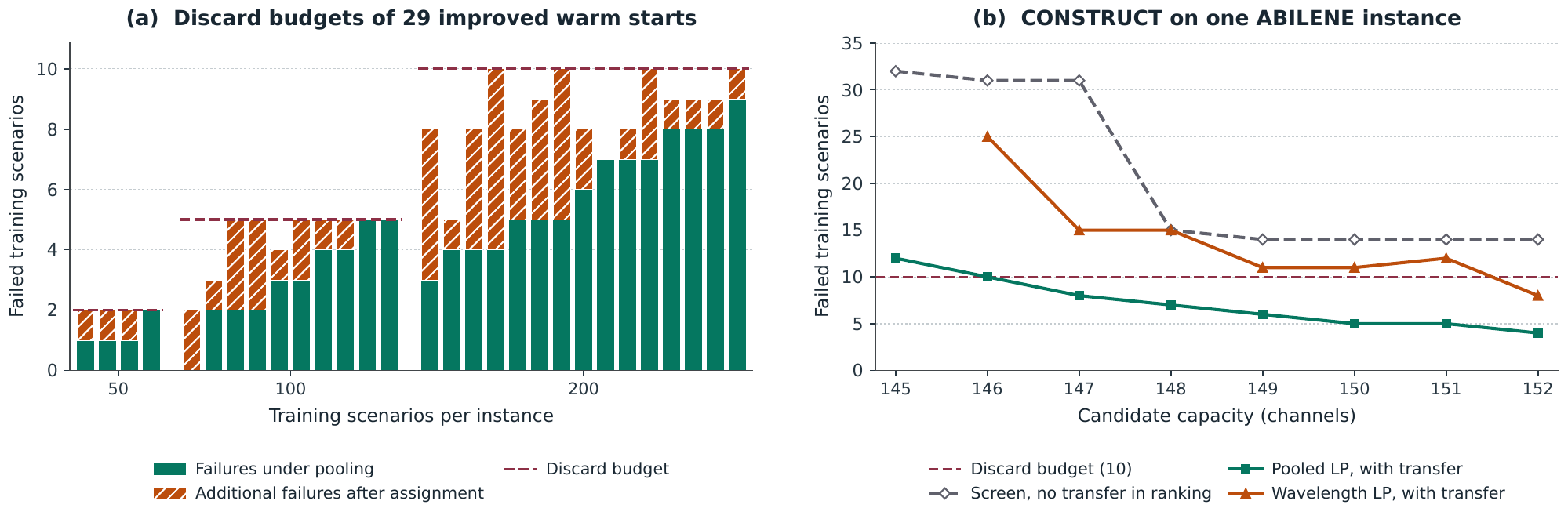}
\caption{(a) Discard budget usage in $29$ improved ABILENE warm starts (one bar per instance). (b) Scenario failures during construction on one such instance ($N=30$, $200$ scenarios, replicate~4, $L^{\mathrm{I}}=145$).}\label{fig:theory-diagnostics}
\end{figure}
Feasibility under pooling alone, however, does not ensure wavelength compatibility. This motivates favoring placements that leave more of the discard budget available for wavelength conflicts. Indeed, in $25$ of these $29$ designs, wavelength assignment consumed part or all of the remaining budget (Figure~\ref{fig:theory-diagnostics}(a)).

Figure~\ref{fig:theory-diagnostics}(b) shows how \construct{} accommodates wavelength conflicts by adding channels. Without transfer, the screen rejected every placement tested. With transfer, failures at $146$ channels rose from ten under pooling to $25$ after \greedy{}, exceeding the discard budget of ten. At $152$ channels, the counts fell to four and eight, respectively, yielding a design saving four channels over $U^0$ in $11.28$s.

\paragraph{Algorithmic performance on larger samples.}
Across the $465$ instances with $300$--$1{,}000$ scenarios (Sections~\ref{sec:udnud} and~\ref{sec:traffic-concentration}), the mean gap was $4.17\%$. Phase~I solved only $105$ link-count relaxations, with larger discard budgets proving particularly challenging. Guided by Phase~I cuts, \construct{} averaged $19$s per instance and improved $453$ initial designs, accounting for $82.7\%$ of total savings versus $39.2\%$ in Table~\ref{tab:algorithm-performance}. Branch-and-cut improved $372$ warm starts, with deletion descent and wavelength reassignment contributing $74.7\%$ and $20.2\%$ of the additional savings, respectively.

\subsection{Value of modeling traffic uncertainty}\label{sec:vos}

To isolate the value of modeling traffic uncertainty from that of optimizing capacity placement, we compare uniform designs on ABILENE obtained under continuous routing (Table~\ref{tab:relia}). The quantile rule (Proposition~\ref{prop:hierarchy}) yields one optimal stochastic design per training sample of $100$, $200$, or $400$ scenarios. As a deterministic benchmark ($+0$), we determine the minimum number of wavelengths per link needed to serve all requests in each training scenario separately. To hedge against uncertainty, we also consider two variants ($+10$ and $+20$) that augment each scenario with $10$ and $20$ randomly drawn reserve requests, respectively. We average results over all designs under each policy. At the original volume $N$, mean test reliability was $97.21\%$ under stochastic planning versus $64.30\%$, $90.79\%$, and $98.40\%$, respectively. Only the $+20$ deterministic policy exceeded the $95\%$ target on average in every setting, yet stochastic planning used $7.2\%$--$17.6\%$ less capacity.

At $N=30$, the $+10$ policy nearly matched mean stochastic capacity ($209.82$ versus $210$ channels), yet its mean reliability was $93.18\%$ versus $97.95\%$. All stochastic designs installed seven wavelengths per link. Under $+10$, installing one fewer reduced reliability by $11.35$ percentage points, whereas installing one more gained only $1.75$.

\subsection{Value of non-uniform wavelength dimensioning}\label{sec:udnud}

\paragraph{Equal prescribed risk levels.}
Uniform dimensioning requires adding each wavelength on every link. Allowing link-specific wavelength sets saved capacity on all $60$ ABILENE samples with $300$--$1{,}000$ scenarios at $5\%$ risk, averaging $28.92\%$ (Table~\ref{tab:udnud}). Closing all remaining optimality gaps could raise mean savings to at most $30.04\%$. Indeed, since $L^{\mathrm{II}}$ lower-bounds the optimal non-uniform cost (Section~\ref{sec:sol3}), savings relative to the optimal uniform cost $C_{\mathrm{ref}}$ cannot exceed $1-L^{\mathrm{II}}/C_{\mathrm{ref}}$ per sample. Our algorithm thus captured at least $96\%$ of the maximum possible mean savings.

\begin{table}[htbp]
\centering\footnotesize
\caption{ABILENE at $(\thresholdccp,\thresholdccpdemand)=(0.05,0)$. Five-sample means of capacity (channels), optimality gap (\%), test reliability (\%), design time (s), and paired savings (\%) relative to \usaalp{}.}\label{tab:udnud}
\setlength{\tabcolsep}{4.3pt}
\renewcommand{\arraystretch}{0.9}
\begin{tabular}{rr rrrr rrr r}
\toprule
 & & \multicolumn{4}{c}{Non-uniform (\saalp{})} & \multicolumn{3}{c}{Uniform (\usaalp{})} & \\
\cmidrule(lr){3-6}\cmidrule(lr){7-9}
$N$ & $|\ScenarioSet|$ & Capacity & Gap & Reliab. & Time & Capacity & Reliab. & Time & Saving \\
\midrule
30 & 300 & 149.8 & 0.93 & 90.61 & 5813 & 210 & 97.95 & 0.13 & 28.67 \\
30 & 500 & 148.6 & 1.08 & 90.66 & 6621 & 210 & 97.95 & 0.20 & 29.24 \\
30 & 700 & 153.0 & 2.09 & 93.12 & 8681 & 210 & 97.95 & 0.27 & 27.14 \\
30 & 1000 & 153.0 & 2.87 & 93.54 & 9120 & 210 & 97.95 & 0.38 & 27.14 \\
40 & 300 & 184.0 & 1.09 & 88.78 & 6787 & 270 & 98.60 & 0.13 & 31.85 \\
40 & 500 & 186.2 & 1.29 & 91.18 & 8149 & 270 & 98.60 & 0.20 & 31.04 \\
40 & 700 & 188.2 & 1.49 & 92.61 & 8664 & 270 & 98.60 & 0.27 & 30.30 \\
40 & 1000 & 188.6 & 2.33 & 93.42 & 9189 & 270 & 98.60 & 0.37 & 30.15 \\
50 & 300 & 218.2 & 0.92 & 88.43 & 7376 & 306 & 95.75 & 0.12 & 28.58 \\
50 & 500 & 223.0 & 1.07 & 91.74 & 8580 & 306 & 95.75 & 0.20 & 27.02 \\
50 & 700 & 223.6 & 1.79 & 92.41 & 9240 & 306 & 95.75 & 0.26 & 26.82 \\
50 & 1000 & 225.2 & 2.04 & 93.12 & 9348 & 318 & 97.45 & 0.37 & 29.04 \\
\bottomrule
\end{tabular}
\end{table}

\paragraph{Comparable mean test reliability.}
The capacity savings in Table~\ref{tab:udnud} came at the expense of lower test reliability ($91.64\%$ versus $97.58\%$ on average). To assess how much of the savings persists at comparable reliability, we tightened training risk from $5\%$ to $1\%$ for non-uniform designs alone on $45$ separate samples of $700$ scenarios across all three networks (Table~\ref{tab:matched-reliability}). An additional $11$ channels on average raised mean reliability from $92.94\%$ to $96.76\%$, close to the uniform $96.96\%$. Mean savings remained substantial at $20.93\%$. 

\paragraph{Value of wavelength choice.}
Non-uniform dimensioning allows both the number and choice of wavelengths to vary by link. To isolate the latter benefit, we impose the prefix restriction of Section~\ref{sec:sol1} on the $45$ ABILENE instances in Table~\ref{tab:algorithm-performance}. Nesting provably increased the minimum investment on $40$ instances (Appendix~\ref{app:prefix-test}). 

\subsection{Value of routing flexibility in planning}\label{sec:routing-study}

Our model incorporates flexible RWA recourse, allowing longer routes to bypass congested links. To quantify the investment savings from anticipating this flexibility, we compare \saalp{} with its restriction to shortest paths in terms of hop count (minimum-hop routing) on the $15$ ABILENE samples of $700$ scenarios in Table~\ref{tab:matched-reliability}. We retain the same $W$ and evaluate all designs under flexible RWA (Appendix~\ref{app:shortest-path-benchmark}).

At $5\%$ risk, our designs saved capacity on all $15$ samples, averaging $15.25\%$ relative to the minimum-hop optimum (Table~\ref{tab:vrwa}), close to the $16.79\%$ upper bound implied by $L^{\mathrm{II}}$. The additional capacity installed under minimum-hop routing, however, yielded higher mean test reliability ($98.32\%$ versus $93.12\%$). As in Section~\ref{sec:udnud}, we therefore  tightened training risk to $1\%$ for our model alone. Mean test reliability rose to $96.82\%$, narrowing the difference. Even under this stricter requirement, our designs saved $15$--$28$ channels per sample, averaging $9.55\%$, while exceeding $95\%$ test reliability on every sample.

\subsection{Sensitivity to service requirements and traffic concentration}\label{sec:traffic-concentration}
We examine how service requirements influence capacity needs and how traffic concentration shapes capacity placement. Each study covers all three networks, with $45$ samples of $700$ scenarios per level (Tables~\ref{tab:risk-sensitivity}--\ref{tab:center-usage}). Overall means refer to non-uniform designs.
\begin{figure}[htbp]
\centering
\includegraphics[width=0.94\linewidth]{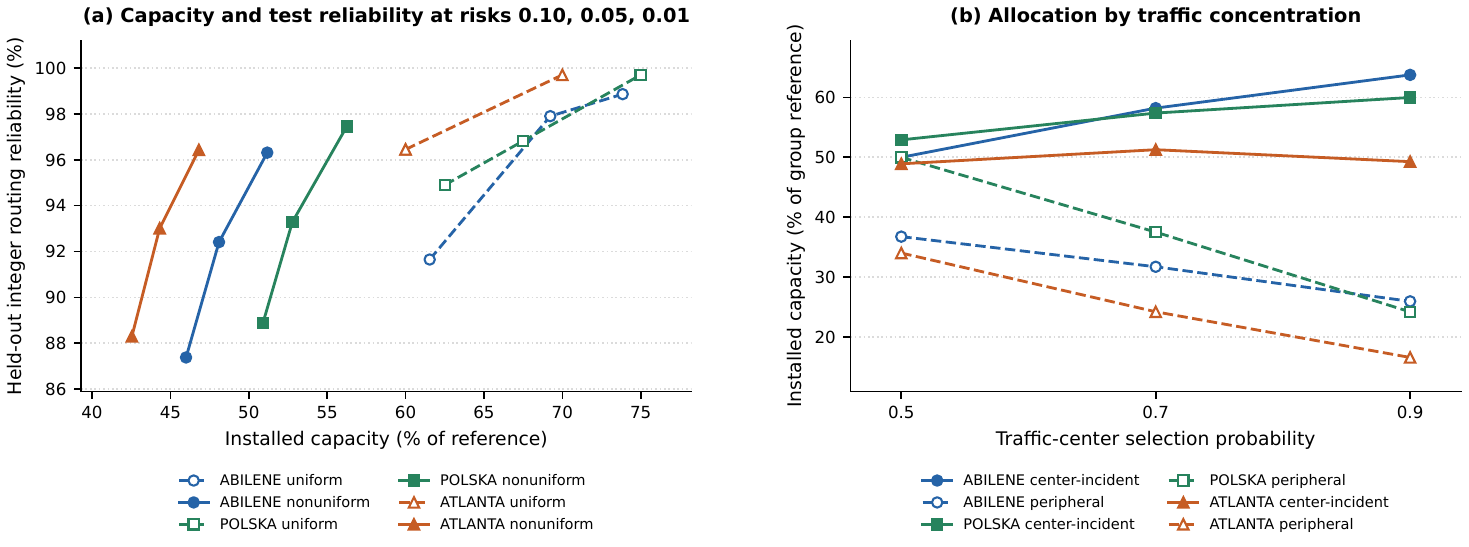}
\caption{Means at $N=40$. (a) Capacity usage and test reliability at $\thresholdccp=0.10,0.05,0.01$ from left to right ($\thresholdccpdemand=0$). The first two uniform points coincide on ATLANTA\@. (b) Capacity usage on links incident to traffic centers and peripheral links as concentration increases. Appendix~\ref{app:traffic-concentration} defines usage.}\label{fig:policy-insights}
\end{figure}

\paragraph{Scenario risk and within-scenario blocking.}
A planner can reduce investment by tolerating more frequent service failures ($\thresholdccp$) or greater blocking within scenarios ($\thresholdccpdemand$). We vary each separately, fixing training samples and $W$ within each study.

With full service as the target ($\thresholdccpdemand=0$), tightening $\thresholdccp$ from $0.10$ to $0.01$ raised mean test reliability from $87.91\%$ to $96.76\%$ at an average cost of $18$ additional channels (Figure~\ref{fig:policy-insights}(a)). At $\thresholdccp=0.05$, raising $\thresholdccpdemand$ from $0$ to $0.10$ reduced mean capacity by $22.3\%$. Reliability remained near $93\%$, although the relaxed target permits blocking four of $40$ requests.

Despite open gaps, our bounds certify savings at optimality (Appendix~\ref{app:traffic-concentration}). Raising $\thresholdccp$ from $0.01$ to $0.05$ saves at least four channels on every sample, with further savings certified on $27$ at $0.10$. Both increases in $\thresholdccpdemand$ (to $0.05$ and $0.10$) yield savings on every sample.

\paragraph{Traffic concentration.}
Modest changes in total investment can conceal substantial shifts in where capacity is needed. To examine this effect, we vary the probability $c$ that a request endpoint is one of four traffic centers (Figure~\ref{fig:network-topologies}). We select endpoint groups independently and fix $W$ across levels and replicates for each network and $N$. As $c$ rose from $0.5$ to $0.9$, mean capacity fell from $173.42$ to $156.18$ channels. On ABILENE and POLSKA, additional capacity on links incident to centers offset much of the peripheral savings (Figure~\ref{fig:policy-insights}(b)). At $N=40$, for instance, ABILENE saved $29.2$ channels on peripheral links but only $4.4$ network-wide. On ATLANTA, capacity incident to centers peaked at $c=0.7$, beyond which both link groups contributed to savings.

\section{Conclusion}\label{sec:conclusion}

We introduced a two-stage chance-constrained framework for non-uniform wavelength dimensioning under traffic uncertainty, incorporating RWA recourse to enforce network-wide service requirements. Our two-phase branch-and-cut method pools wavelengths to eliminate wavelength symmetry without weakening the LP bound and transfers dual link prices across scenarios to guide design construction. On real backbone topologies, our method achieved small mean optimality gaps even with large scenario samples.

Our results highlight the substantial investment benefits of modeling traffic uncertainty, optimizing link-specific wavelength sets, and anticipating routing flexibility. Interestingly, even when wavelength continuity leaves the minimum investment unchanged, attaining it may require nonnested wavelength sets. Moreover, traffic concentration can substantially alter where capacity is needed despite modest changes in total investment.

Future research could extend our framework to account for the capacity needed to reroute traffic after link failures. A multistage formulation would allow planners to adapt wavelength investments as traffic evolves. Finally, understanding how network topology, traffic correlations, and the locations of traffic centers jointly shape capacity placement could yield interpretable design rules for large optical networks.
{\emergencystretch=2.5em

}
\clearpage
\begingroup
\setcounter{figure}{0}
\setcounter{table}{0}
\setcounter{equation}{0}
\setcounter{algocf}{0}
\renewcommand{\thefigure}{EC.\arabic{figure}}
\renewcommand{\thetable}{EC.\arabic{table}}
\renewcommand{\theequation}{EC.\arabic{equation}}
\renewcommand{\thealgocf}{EC.\arabic{algocf}}
\begin{APPENDICES}
\ECTheoremsNumberedThrough{}
\raggedbottom{}

\section{Proofs of Structural and Algorithmic Results}\label{app:proofs}\label{app:commodity-aggregation}

\subsection{Uniform Dimensioning and Cost Comparisons}\label{app:costs}

\emph{Proof of Proposition~\ref{prop:hierarchy}.} A common permutation of wavelengths in $U$ and $x$ preserves cost and routing feasibility. For integer $0<n\le|\waveSet|$, summation and equal splitting (Section~\ref{sec:sol1}) show that $n$ common wavelengths suffice in $\xival$ exactly when $n\mathbf1$ permits pooled service. By monotonicity, this is equivalent to $n\ge n_{\xival}^{\min}$. For $n=0$ both conditions reduce to $H_{\xival}=0$. At most $K$ requirements exceed $n$ exactly when $n\ge n_{(|\ScenarioSet|-K)}^{\min}$. The cost $|\edgeSet|n$ and limit $n\le|\waveSet|$ give the result.\Halmos{}

\begin{proposition}[Cost comparisons with integer routing]\label{prop:integer-comparisons}
Let $\nu^{\mathrm{uni\text{-}IP}}$ be the uniform optimum of \saaip{}. Then $\nu^{\mathrm{SAA\text{-}LP}}\le\nu^{\mathrm{SAA\text{-}IP}}\le\nu^{\mathrm{uni\text{-}IP}}$ and $\nu^{\mathrm{uni\text{-}LP}}\le\nu^{\mathrm{uni\text{-}IP}}$. Each inequality can be strict, and $\nu^{\mathrm{SAA\text{-}IP}}$ can lie below $\nu^{\mathrm{prefix}}$ or above $\nu^{\mathrm{uni\text{-}LP}}$, even with $\thresholdccpdemand=K=0$ and finite optima.
\end{proposition}

\emph{Proof.} The inequalities follow by restriction. Take $\thresholdccpdemand=K=0$. In Example~\ref{ex:four-link}, $U^{\text{A}}$ and $U^{\text{uniform}}$ admit integer routings, so $\nu^{\mathrm{SAA\text{-}IP}}=6<7=\nu^{\mathrm{prefix}}<8=\nu^{\mathrm{uni\text{-}IP}}$.

On the directed cycle $0\to1\to2\to0$ with three wavelengths, the first scenario has one request for each of $(0,2),(1,0),(2,1)$. Each pair also occurs alone with two requests in a separate scenario. Hence the two links on each unique path must share at least two wavelengths. Installing $\{1,2\}$ everywhere and splitting each pair's traffic equally yields $\nu^{\mathrm{SAA\text{-}LP}}=\nu^{\mathrm{prefix}}=\nu^{\mathrm{uni\text{-}LP}}=6$.

Integer routing in the first scenario requires three wavelengths since any two paths share a link. With at most seven channels, two links carry the same two wavelengths, limiting every path to those two. Adding wavelength~$3$ on $(0,1),(1,2)$ permits assignments $3,1,2$ in the listed order. Uniformity requires all three everywhere. Thus $\nu^{\mathrm{SAA\text{-}IP}}=8<9=\nu^{\mathrm{uni\text{-}IP}}$.\Halmos{}

\subsection{Proof of Theorem~\ref{thm:wavelength-collapse}}

For fixed $z$, summing~\eqref{eq:conflict}--\eqref{eq:no_source_sink_flow} over wavelengths gives pooled flows under $y(U)$, preserving deliveries and scaled constraints~\eqref{eq:demand}--\eqref{eq:service}. Conversely, set $x_{\edge,\wavelength}^{(s,d)}=\bar x_{\edge}^{(s,d)}/|\waveSet|$ in each scenario. Balance and deliveries are preserved, with loads bounded by $U^{\mathrm{split}}_{\edge,\wavelength}(y)=y_{\edge}/|\waveSet|\le1$. Both maps preserve cost and $y(U^{\mathrm{split}}(y))=y$.\Halmos{}

\subsection{Capacity Repair and Cut Geometry}

\emph{Proof of Proposition~\ref{prop:capacity-repair}.} \emph{Part~(a).} Given a feasible $(t,x)$ in~\eqref{eq: Feasdecomsubrelax}, summing over wavelengths gives a feasible repair $a_{\edge}=\sum_{\wavelength\in\waveSet}t_{\edge,\wavelength}$ and pooled flow $\bar x_{\edge}^{(s,d)}=\sum_{\wavelength\in\waveSet}x_{\edge,\wavelength}^{(s,d)}$ in~\eqref{eq:combined-separator} at the same cost. Thus $\theta^{\mathrm{pool}}(\hat y,\xival)\le\theta(\hat U,\xival)$, including when $\hat U=U^{\mathrm{split}}(\hat y)$.

Conversely, given a pooled repair $a$ and flow $\bar x$, split the existing capacity, additions, and flow equally across wavelengths. Under $U^{\mathrm{split}}_{\edge,\wavelength}(\hat y)=\hat y_{\edge}/|\waveSet|$, set $t_{\edge,\wavelength}=a_{\edge}/|\waveSet|$ and $x_{\edge,\wavelength}^{(s,d)}=\bar x_{\edge}^{(s,d)}/|\waveSet|$. Each channel load is at most $(\hat y_{\edge}+a_{\edge})/|\waveSet|=U^{\mathrm{split}}_{\edge,\wavelength}(\hat y)+t_{\edge,\wavelength}$. As in Theorem~\ref{thm:wavelength-collapse}, balance and deliveries are preserved. Since the repair cost is unchanged, equality follows.

\emph{Part~(b).} For the lower bound, let $t^*$ be an optimal repair. Decompose a routing meeting $H_{\xival}$ under $\hat U+t^*$ into paths by pair and wavelength, discarding cycles. Process the channels in turn. Whenever a channel is overloaded relative to $\hat U$, reduce the flow along paths using it by a total equal to its current overload. Since earlier reductions can only decrease loads, the service lost at $(\edge,\wavelength)$ is at most $t^*_{\edge,\wavelength}$. The resulting routing respects $\hat U$ and loses at most $\mathbf1^\top t^*$ units of service, giving $\Q^{\mathrm{LP}}(\hat U,\xival)\le\theta(\hat U,\xival)$.

For the upper bound, let $\SD_m(\xival)$ collect the pairs admitting paths of at most $m$ hops. By definition of $m$, these pairs account for at least $H_{\xival}$ requests. Take a minimum-shortfall routing under $\hat U$ with deliveries $q^{(s,d)}$, scaled if necessary to total $H_{\xival}-\Q^{\mathrm{LP}}(\hat U,\xival)$. Thus, $\sum_{(s,d)\in\SD_m(\xival)}\bigl(\DnewSAA-q^{(s,d)}\bigr)\ge\Q^{\mathrm{LP}}(\hat U,\xival)$. We can therefore route the shortfall along simple paths of at most $m$ hops, using a common wavelength and adding capacity as needed. Each unit requires at most $m$ units of additional capacity, giving $\theta(\hat U,\xival)\le m\Q^{\mathrm{LP}}(\hat U,\xival)$.

For any $m\ge1$, consider a directed path of $m$ links with one wavelength and one end-to-end request that must be served. If $k$ links lack the channel ($1\le k\le m$), then $\Q^{\mathrm{LP}}(\hat U,\xival)=1$ and $\theta(\hat U,\xival)=k$, as each such link requires one unit of additional capacity. Taking $k=1$ and $k=m$ attains the lower and upper bounds, respectively.\Halmos{}

Let $\hat V$ denote the candidate capacities and $\mathcal C_{\xival}$ the set of nonnegative capacities permitting service. In Phase~I, $\hat V=\hat y$ and $\mathcal C_{\xival}=\cF_{\xival}^{\mathrm{pool}}$. In Phase~II, $\hat V=\hat U$ and $\mathcal C_{\xival}=\{V\ge0:\exists\,x\ge0,\ x\in\mathcal X_{\xival}(V,H_{\xival})\}$. Let $\Pi^0_{\xival}=\{(\lambda,\gamma):\lambda^\top V\ge\gamma\ \forall V\in\mathcal C_{\xival}\}$.

\begin{proposition}[Deepest-cut optimality]\label{prop:seriality-sandwich}
In either phase, for $\hat V\ge0$ and $\mathcal C_{\xival}\ne\emptyset$, the repair cost equals the $\ell_1$-distance from $\hat V$ to $\mathcal C_{\xival}$. If $\hat V\notin\mathcal C_{\xival}$, then
\begin{equation}\label{eq:deepest-cut}
    \min_{V\in\mathcal C_{\xival}}\|V-\hat V\|_1
    \;=\;\max_{(\lambda,\gamma)\in\Pi^0_{\xival}:\,\|\lambda\|_{\infty}\le1}\bigl(\gamma-\lambda^\top\hat V\bigr)
    \;=\;\max_{(\lambda,\gamma)\in\Pi^0_{\xival}:\,\lambda\ne0}\frac{\gamma-\lambda^\top\hat V}{\|\lambda\|_{\infty}}.
\end{equation}
For $z_{\xival}=0$, both maxima are attained by~\eqref{eq:aggregationcut} in Phase~I and~\eqref{eq:basiccut-z} in Phase~II\@.
\end{proposition}

\emph{Proof.} In either phase, $\mathcal C_{\xival}$ is polyhedral by projection and upward closed since increasing capacities preserves routing feasibility. Thus, replacing $V\in\mathcal C_{\xival}$ by $\max\{V,\hat V\}$ preserves feasibility without increasing the distance to $\hat V$. Restricting the minimum to $V\ge\hat V$ gives~\eqref{eq:combined-separator} with $a=V-\hat y$ or~\eqref{eq: Feasdecomsubrelax} with $t=V-\hat U$.

Suppose $\hat V\notin\mathcal C_{\xival}$ and let $V^*$ be a nearest point in $\mathcal C_{\xival}$. For any $(\lambda,\gamma)\in\Pi^0_{\xival}$, validity at $V^*$ gives $\gamma-\lambda^\top\hat V\le\lambda^\top(V^*-\hat V)\le\|\lambda\|_\infty\|V^*-\hat V\|_1$. Thus neither maximum in~\eqref{eq:deepest-cut} exceeds the repair cost.

Now take $(\lambda,\gamma)=(h,b)$ in Phase~I or $(\alpha,\beta)$ in Phase~II\@. Since the repair cost is zero throughout $\mathcal C_{\xival}$, weak duality gives $(\lambda,\gamma)\in\Pi^0_{\xival}$. At $\hat V$, strong duality gives $\gamma-\lambda^\top\hat V=\|V^*-\hat V\|_1>0$. The preceding inequality thus implies $\|\lambda\|_\infty\ge1$, while dual feasibility gives $\|\lambda\|_\infty\le1$. Hence $\|\lambda\|_\infty=1$ and both maxima are attained.\Halmos{}

\subsection{Grouped Separator and Proof of Proposition~\ref{prop:commodity-aggregation}}\label{app:grouped-separator}

For each $s\in\mathcal S_{\xival}$, let $\mathcal D_{\xival}(s)=\{d:(s,d)\in\SD(\xival)\}$ and set $q_{\wavelength}^{(s,v)}=0$ for $v\notin\mathcal D_{\xival}(s)$. Write $b_v(g)=\sum_{\edge\in\nodefunc^+(v)}g_{\edge}-\sum_{\edge\in\nodefunc^-(v)}g_{\edge}$ for the net outflow at $v$. In terms of the flows $f$ and deliveries $q$ of Section~\ref{sec:scenario-separation}, the source-grouped separator is
\BSE\label{eq:source-separator}
\begin{alignat}{2}
    \theta^{\mathrm{src}}(\hat{U},\xival):=\min\quad
        & \sum_{\edge\in\edgeSet}\sum_{\wavelength\in\waveSet}t_{\edge,\wavelength}
        &\quad& \label{eq:source-objective} \\
    \text{s.t.}\quad
        & \sum_{s\in\mathcal S_{\xival}}f_{\edge,\wavelength}^{s}-t_{\edge,\wavelength}
          \le\hat{U}_{\edge,\wavelength}
        && \edge\in\edgeSet,\ \wavelength\in\waveSet, \label{eq:source-capacity}\\
        & b_s(f_{\cdot,\wavelength}^{s})=\sum_{d\in\mathcal D_{\xival}(s)}q_{\wavelength}^{(s,d)}
        && s\in\mathcal S_{\xival},\ \wavelength\in\waveSet, \label{eq:source-balance}\\
        & b_v(f_{\cdot,\wavelength}^{s})=-q_{\wavelength}^{(s,v)}
        && s\in\mathcal S_{\xival},\ v\in\nodeSet\setminus\{s\},\ \wavelength\in\waveSet, \label{eq:source-withdrawal}\\
        & \sum_{\wavelength\in\waveSet}\sum_{\edge\in\nodefunc^-(s)}f_{\edge,\wavelength}^{s}=0
        && s\in\mathcal S_{\xival}, \label{eq:source-no-inflow}\\
        & \sum_{\wavelength\in\waveSet}q_{\wavelength}^{(s,d)}\le\DnewSAA
        && (s,d)\in\SD(\xival), \label{eq:source-demand}\\
        & \sum_{(s,d)\in\SD(\xival)}\sum_{\wavelength\in\waveSet}q_{\wavelength}^{(s,d)}\ge H_{\xival},
        && f,q,t\ge 0.\label{eq:source-service}
\end{alignat}
\ESE{}
The constraints defining $\mathcal X^{\mathrm{src}}_{\xival}(\bar U,\bar h)$ are~\eqref{eq:source-capacity}--\eqref{eq:source-service} with $t=0$, $\hat U=\bar U$, and $H_{\xival}=\bar h$.

\emph{Proof.} Fix $\xival$, $\bar U\ge0$, and $\bar h\ge0$. Given a nonnegative flow $x\in\mathcal X_{\xival}(\bar U,\bar h)$, set
\[
 q_{\wavelength}^{(s,d)}=\sum_{\edge\in\nodefunc^+(s)}x_{\edge,\wavelength}^{(s,d)},\qquad
 f_{\edge,\wavelength}^{s}=\sum_{d\in\mathcal D_{\xival}(s)}x_{\edge,\wavelength}^{(s,d)}.
\]
By~\eqref{eq:flow_balance}--\eqref{eq:no_source_sink_flow}, each pair's net outflow on wavelength $\wavelength$ is $q_{\wavelength}^{(s,d)}$ at $s$ and zero at intermediate nodes. Since net outflows sum to zero, the net outflow at $d$ is $-q_{\wavelength}^{(s,d)}$. Summing over $d$ gives~\eqref{eq:source-balance}--\eqref{eq:source-withdrawal}, while~\eqref{eq:no_source_sink_flow} ensures~\eqref{eq:source-no-inflow}. Constraints~\eqref{eq:conflict} and~\eqref{eq:demand}--\eqref{eq:service} yield~\eqref{eq:source-capacity} at $t=0$ and~\eqref{eq:source-demand}--\eqref{eq:source-service}, respectively.

Conversely, take $(f,q)\in\mathcal X^{\mathrm{src}}_{\xival}(\bar U,\bar h)$. For each $s,\wavelength$, add an artificial sink $v^*$ and arcs $(d,v^*)$ carrying $q_{\wavelength}^{(s,d)}$ for all $d\in\mathcal D_{\xival}(s)$. By~\eqref{eq:source-balance}--\eqref{eq:source-withdrawal}, the extended flow satisfies balance at every node except $s$ and $v^*$. Decompose it into simple $s$--$v^*$ paths and cycles. Since no cycle uses a sink arc, the paths ending in $(d,v^*)$ carry a total of $q_{\wavelength}^{(s,d)}$. Removing their last arcs yields simple $s$--$d$ paths, none entering $s$ or leaving $d$. Paths passing through $d$ to other destinations are assigned to their respective pairs. Summing path flows by pair and wavelength gives a nonnegative $x$ satisfying~\eqref{eq:flow_balance}--\eqref{eq:no_source_sink_flow}. Preserving each delivery ensures~\eqref{eq:demand}--\eqref{eq:service}, and discarding cycles cannot increase channel loads, preserving~\eqref{eq:conflict}.

Applying this equivalence at $(\hat U+t,H_{\xival})$ for every $t\ge0$ gives identical feasible repairs and objectives, hence equal optimal values even when both are infinite. Reversing all links and request pairs, with capacities carried over to the reversed links, gives destination grouping. A single layer with capacities $\hat y+a$ gives the pooled case.\Halmos{}

\begin{corollary}[LP bounds with complete cut families]\label{cor:master-relaxations}
In both LPs, impose $0\le z\le\mathbf1$, $\sum_{\xival\in\ScenarioSet}z_{\xival}\le K$, and $z_{\xival}=1$ for the mandatory discards $\xival\in D$ (Section~\ref{sec:sol2}). The Phase~I LP minimizes $\sum_{\edge\in\edgeSet}y_{\edge}$ subject to these constraints, $0\le y\le|\waveSet|\mathbf1$, and all cuts~\eqref{eq:aggregationcut}. The Phase~II LP minimizes $c(U)$ subject to the same discard constraints, $0\le U\le\mathbf1$, and all cuts~\eqref{eq:basiccut-z}. Both cut families range over all dual-feasible solutions for each $\xival\notin D$. The two LPs have the same optimal value.
\end{corollary}

\emph{Proof.} For $\xival\notin D$, scaling request bounds and the service target by $\tau=1-z_{\xival}$ leaves both dual feasible sets unchanged. Scaling a full-installation routing by $\tau$ ensures finite repair costs. By strong duality, these costs are the maxima of $\tau b-h^\top y$ and $\tau\beta-\alpha^\top U$ over the respective dual feasible sets. Since repair costs are nonnegative, each vanishes exactly when all corresponding cuts hold. The flow decomposition in the proof of Proposition~\ref{prop:commodity-aggregation} applies unchanged to scaled deliveries. Thus the cuts enforce exactly the scaled routing requirements of Section~\ref{sec:strength}. With the same mandatory discards in both LPs, Theorem~\ref{thm:wavelength-collapse} gives the result.\Halmos{}

\subsection{Proof of Theorem~\ref{thm:metric-transfer}}

\emph{Part~(a).} For $h\ge0$, decompose a feasible pooled routing into paths and cycles by pair. Each unit delivered for $(s,d)$ uses capacity worth at least $d_h(s,d)$, so $h^\top y\ge\sum_{(s,d):\,q_{sd}>0}q_{sd}d_h(s,d)$, where $q_{sd}$ denotes the delivery. Only reachable pairs enter the sum. Since $q_{sd}\le\DnewSAA$, we may distribute it over the $\DnewSAA$ copies of this distance with weight at most one per copy. The total weight is at least $H_{\xival}$. Assigning unit weight to the $H_{\xival}$ cheapest copies minimizes the sum, giving $h^\top y\ge B_{\xival}(h)$, also for $H_{\xival}=0$.

\emph{Part~(b).} For $\xival\notin D$, full installation guarantees a finite optimal repair $a^*$ at $y$. Part~(a) at $y+a^*$ gives
\[
 B_{\xival}(h)-h^\top y\le h^\top a^*\le\mathbf1^\top a^*=\theta^{\mathrm{pool}}(y,\xival)
 \qquad \forall\,h\in{[0,1]}^{\edgeSet}.
\]
Take any optimal dual pair $(h^*,b^*)$. Route the $H_{\xival}$ cheapest requests under $h^*$ along simple shortest paths, and let $y^*$ be the resulting loads. These capacities may exceed installation bounds but require zero repair in~\eqref{eq:combined-separator}. Since the dual feasible set is independent of capacity, weak duality gives $b^*\le{(h^*)}^\top y^*=B_{\xival}(h^*)$. By strong duality at $y$,
$\theta^{\mathrm{pool}}(y,\xival)=b^*-{(h^*)}^\top y\le B_{\xival}(h^*)-{(h^*)}^\top y\le\theta^{\mathrm{pool}}(y,\xival)$.
Equality throughout gives $b^*=B_{\xival}(h^*)$ and the claimed equality.\Halmos{}

\subsection{Channel Deletion and Reuse of Routing Witnesses}

\begin{proposition}[Monotonicity and witness reuse]\label{prop:failure-budget}
For $U',U\in\mathcal U$ with $U'\le U$, $F(U)\subseteq F(U')$. In particular, if channel $(\edge,\wavelength)$ is installed in $U'$, then $|F(U-e_{\edge,\wavelength})|>K$ implies $|F(U'-e_{\edge,\wavelength})|>K$, where $e_{\edge,\wavelength}$ has a single one at $(\edge,\wavelength)$ and zeros elsewhere. More generally, a routing witness remains valid under any design containing all channels it uses.
\end{proposition}

\emph{Proof.} Reducing $U$ to $U'$ tightens only~\eqref{eq:conflict}, proving the inclusion. Apply it to $U'-e_{\edge,\wavelength}\le U-e_{\edge,\wavelength}$ for the implication. Since unused channels carry zero flow, retaining the used channels suffices for~\eqref{eq:conflict}.\Halmos{}

\subsection{Integrality of Continuous Routing for Fixed Designs}

\begin{remark}[Integrality and competition for wavelengths]\label{rem:single-endpoint}
For a binary $U$ and a single source $s$, connect a super-source to each $(s,\wavelength)$ with capacity $N(\xival)$. In each layer retain installed links not entering $s$, with unit capacity. For each destination $d$, connect all $(d,\wavelength)$ to a collector $d'$ and $d'$ to a common sink, each arc of capacity $\DnewSAA$. By Proposition~\ref{prop:commodity-aggregation}, these flows and continuous routings attain the same deliveries. An integral maximum flow of value $F^*$ decomposes after cycle removal into unit lightpaths, so $\Q^{\mathrm{LP}}(U,\xival)=\max\{0,H_{\xival}-F^*\}=\Q^{\mathrm{IP}}(U,\xival)$. Reverse links for a single destination.

On an oriented tree with full service and at most two wavelengths, fractional feasibility implies integer feasibility. Given a feasible fractional routing, each requested pair has a unique directed path. Add an empty second layer if needed. The link-path incidence matrix $A$ is a totally unimodular network matrix, since a return arc from each destination to its source closes a fundamental cycle traversing all path arcs forward. For request vector $r$, a split $(x,r-x)$ is feasible exactly when $Ar-U_{\cdot,2}\le Ax\le U_{\cdot,1}$ and $0\le x\le r$. With integral right-hand sides, this nonempty bounded polyhedron has an integral vertex.

With three wavelengths, consider the oriented tree formed by the paths $p_{ij}\to a_i\to v\to d_j$ for $i,j\in\{1,2,3\}$, with one request per path and $H_{\xival}=9$. All three labels are installed on the six shared links. The matrices give, respectively, the sets on the private links $p_{ij}\to a_i$ and an assignment serving eight requests.
\[
 \begin{pmatrix}
 \{1\}&\{2,3\}&\{2,3\}\\
 \{2,3\}&\{1,2\}&\{1,3\}\\
 \{2,3\}&\{1,3\}&\{1,2\}
 \end{pmatrix}
 \qquad
 \begin{pmatrix}
 1&2&3\\
 3&1&\text{--}\\
 2&3&1
 \end{pmatrix}
\]
Splitting each request equally among its available labels loads each shared channel by one. An integer assignment $(\wavelength_{ij})$ serving all nine would form a Latin square, since each row shares $a_i\to v$ and each column shares $v\to d_j$. A first row $(1,2,3)$ forces $\wavelength_{22}=\wavelength_{23}=1$, whereas $(1,3,2)$ forces $\wavelength_{32}=\wavelength_{33}=1$. Thus $\Q^{\mathrm{LP}}(U,\xival)=0<1=\Q^{\mathrm{IP}}(U,\xival)$.
\end{remark}
\section{Phase~II Callback and Implementation Details}\label{app:method-details}

Algorithm~\ref{alg:final-method} for \phaseiimp{} starts with $(U^*,z^*)=(U^{\mathrm{ws}},z^{\mathrm{ws}})$, $C=c(U^*)$, $C_{\mathrm{del}}=+\infty$, and $\mathcal Y=\emptyset$. Thus deletion runs at the first integer callback if time permits, even on rejection. Across calls, $C_{\mathrm{del}}$ records the cost after the last descent and $\mathcal Y$ the counts of candidates cheaper than the incumbent at callback entry. Interrupted separation leaves the last certified incumbent in force.

\begin{figure}[htbp]
\begin{minipage}{\linewidth}
\centering
\scalebox{0.85}{%
\begin{minipage}{\linewidth}
\begin{algorithm}[H]
\footnotesize
\DontPrintSemicolon{}
\caption{\small Phase~II callback at an integer candidate $(\hat U,\hat z)$}\label{alg:final-method}
Set $C_{\mathrm{in}}\gets C$ and $\hat y\gets y(\hat U)$\;
Determine $F(\hat U)$ by including $D$ and solving~\eqref{eq:source-separator} or its destination counterpart for each $\xival\notin D$\;
Add~\eqref{eq:basiccut-z} as a lazy constraint for each $\xival\in F(\hat U)$ with $\hat z_{\xival}=0$\;
\lIf{no cut was added and $c(\hat U)<C$}{$(U^*,z^*)\gets(\hat U,\hat z)$ and $C\gets c(\hat U)$}
\If{$C<C_{\mathrm{del}}$ and deletion time remains}{
    Run deletion descent from $(U^*,z^*)$, updating $(U^*,z^*)$ and $C$ after each certified removal\;
    Set $C_{\mathrm{del}}\gets C$\;
}
Set $\mathrm{unseen}\gets(\hat y\notin\mathcal Y)$\;
\lIf{$c(\hat U)<C_{\mathrm{in}}$}{$\mathcal Y\gets\mathcal Y\cup\{\hat y\}$}
\If{$c(\hat U)<C$}{
    \uIf{$|F(\hat U)|\le K$}{
        Set $U^*\gets\hat U$, $z^*_{\xival}\gets\mathbf 1_{\{\xival\in F(\hat U)\}}$ for all $\xival\in\ScenarioSet$, and $C\gets c(\hat U)$\;
    }
    \ElseIf{$\mathrm{unseen}$ and reassignment time remains}{
        Test $\hat y$ under full conversion\;
        \If{$|F^{\mathrm{pool}}(\hat y)|\le K$}{
            Apply \greedy{} to $\hat y$ and test the assignment by wavelength LPs\;
            \lIf{certified}{update $(U^*,z^*)$ and $C$}
        }
    }
}
\end{algorithm}
\end{minipage}}
\end{minipage}
\end{figure}

\paragraph{Cut coefficients and search decisions.}
We treat repairs up to $10^{-6}$ as zero. To guard against roundoff, we cap each cut intercept at the sum of the $H_{\xival'}$ smallest request distances in the generating scenario $\xival'$, counting multiplicities. In Phase~II we first minimize each distance over wavelengths. Rounding nonnegative prices down solely for this cap preserves validity by the path argument in part~(a) of Theorem~\ref{thm:metric-transfer}.

For $(h,b,\xival')\in\mathcal A$, deletion rules out $\xival'$ if $b-h^\top y>10^{-6}$ after removal. For ranking and screening, \construct{} instead uses $B_{\xival}(h)$ for every scenario $\xival$, with a violation tolerance of $10^{-6}\max\{1,\|h\|_\infty\}$.

In the initial heuristic, we verify service by fixing $U=\hat U$ in~\eqref{eq:augmentation_score}. Pooled screening groups flows by source and fixes deliveries at request counts only under full service. Deletion prioritizes scenarios discarded at the outset or failing in earlier trials of the descent. For both warm starts and for designs submitted after deletion or reassignment, we apply a common permutation across links so that wavelengths installed on more links receive lower indices.

\paragraph{Routing on a fixed design.}
For \construct{}, reassignment, and deletion, let $\mathcal P_{sd,\wavelength}(U)$ contain all simple directed $s$--$d$ paths on installed layer $\wavelength$. For path flows $\eta$ with deliveries $q^{(s,d)}=\sum_{\wavelength}\sum_{P\in\mathcal P_{sd,\wavelength}(U)}\eta_{P,\wavelength}^{(s,d)}$, $U\in\cF_{\xival}$ exactly when the following system is feasible.
\begin{equation}\label{eq:fixed-layout-certificate}
\begin{aligned}
   &\sum_{(s,d)\in\SD(\xival)}
      \sum_{\substack{P\in\mathcal P_{sd,\wavelength}(U)\\ \edge\in P}}
          \eta_{P,\wavelength}^{(s,d)}
      \le U_{\edge,\wavelength} && \forall\,\edge\in\edgeSet,\ \wavelength\in\waveSet,\\
   &q^{(s,d)}\le\DnewSAA && \forall\,(s,d)\in\SD(\xival),\\
   &\sum_{(s,d)\in\SD(\xival)}q^{(s,d)}\ge H_{\xival},\qquad \eta\ge 0. &&
\end{aligned}
\end{equation}
Dropping cycles in an arc-flow decomposition preserves deliveries without increasing loads. Conversely, summing path flows by pair and wavelength gives an arc flow satisfying~\eqref{eq:subproblem}.

We accept only witnesses satisfying~\eqref{eq:fixed-layout-certificate} within $10^{-7}$ before the deadline. Inconclusive tests establish neither service nor failure. In \construct{} and reassignment, we stop testing a design once we have $|\ScenarioSet|-K$ witnesses or too few untested scenarios remain to reach that number. Deletion enumerates paths once per descent, setting removed capacities to zero. An inconclusive test ends the descent, preserving certified removals.

\paragraph{Search limits.}
Both master problems use one thread, seed~$0$, and automatic cuts, with downward branching in \phaseiimp{}. Within Phase~II, \construct{} receives up to $300$s (at most half the budget) and permits $12$ improving transfers per cost. Each \greedy{} call uses seed~$0$ and at most $20{,}000$ proposals. Reassignment receives $10$s per call and $45$s overall, deletion $300$s overall.
\FloatBarrier{}
\section{Benchmark Formulations and Detailed Numerical Results}\label{app:numerical-results}
\setlength{\floatsep}{10pt plus 2pt minus 1pt}
\setlength{\textfloatsep}{12pt plus 2pt minus 1pt}
\setlength{\intextsep}{10pt plus 2pt minus 1pt}

By default, we report five-sample means at $(\thresholdccp,\thresholdccpdemand)=(0.05,0)$.

\begin{figure}[htbp]
\centering
\subfigure[ABILENE ($12$ nodes, $30$ links)]{\makebox[.31\linewidth][c]{\resizebox{.20\linewidth}{!}{%
\tikzset{every picture/.style={line width=0.55pt}}
\begin{tikzpicture}[x=0.75pt,y=0.75pt,yscale=-0.8,xscale=0.8]
\draw [line width=0.75]    (258.82,115.59) -- (260.12,170.27) ;
\draw [line width=0.75]    (260.46,113.43) -- (327.04,153.67) ;
\draw [line width=0.75]    (260.42,172.54) -- (327.04,153.67) ;
\draw [line width=0.75]    (262.19,176.11) -- (276.03,190.82) ;
\draw [line width=0.75]    (282.31,192.89) -- (369.43,211.5) ;
\draw [line width=0.75]    (327.04,153.67) -- (361.7,165.61) ;
\draw [line width=0.75]    (363.63,166.76) -- (369.43,211.5) ;
\draw [line width=0.75]    (363.63,166.76) -- (402.52,160.98) ;
\draw [line width=0.75]    (369.43,211.5) -- (405.22,187.17) ;
\draw [line width=0.75]    (405.22,187.17) -- (417.06,201.37) ;
\draw [line width=0.75]    (402.52,160.98) -- (405.22,187.17) ;
\draw [line width=0.75]    (395.89,149.57) -- (402.52,160.98) ;
\draw [line width=0.75]    (405.22,187.17) -- (439.1,164.06) ;
\draw [line width=0.75]    (403.32,142.14) -- (451.04,154.82) ;
\draw [line width=0.75]    (439.1,164.06) -- (451.04,154.82) ;
\draw  [draw opacity=0][fill={rgb, 255:red, 155; green, 155; blue, 155 }  ,fill opacity=1 ][line width=0.75]  (253.03,113.43) .. controls (253.03,109.33) and (256.36,106) .. (260.46,106) .. controls (264.56,106) and (267.89,109.33) .. (267.89,113.43) .. controls (267.89,117.53) and (264.56,120.86) .. (260.46,120.86) .. controls (256.36,120.86) and (253.03,117.53) .. (253.03,113.43) -- cycle ;
\draw  [draw opacity=0][fill={rgb, 255:red, 155; green, 155; blue, 155 }  ,fill opacity=1 ][line width=0.75]  (356.2,166.76) .. controls (356.2,162.66) and (359.52,159.33) .. (363.63,159.33) .. controls (367.73,159.33) and (371.06,162.66) .. (371.06,166.76) .. controls (371.06,170.86) and (367.73,174.19) .. (363.63,174.19) .. controls (359.52,174.19) and (356.2,170.86) .. (356.2,166.76) -- cycle ;
\draw  [draw opacity=0][fill={rgb, 255:red, 155; green, 155; blue, 155}  ,fill opacity=1 ][line width=0.75]  (252.99,172.54) .. controls (252.99,168.43) and (256.32,165.11) .. (260.42,165.11) .. controls (264.53,165.11) and (267.85,168.43) .. (267.85,172.54) .. controls (267.85,176.64) and (264.53,179.97) .. (260.42,179.97) .. controls (256.32,179.97) and (252.99,176.64) .. (252.99,172.54) -- cycle ;
\draw  [draw opacity=0][fill={rgb, 255:red, 255; green, 0; blue, 0}  ,fill opacity=1 ][line width=0.75]  (268.6,190.82) .. controls (268.6,186.71) and (271.93,183.39) .. (276.03,183.39) .. controls (280.14,183.39) and (283.46,186.71) .. (283.46,190.82) .. controls (283.46,194.92) and (280.14,198.25) .. (276.03,198.25) .. controls (271.93,198.25) and (268.6,194.92) .. (268.6,190.82) -- cycle ;
\draw  [draw opacity=0][fill={rgb, 255:red, 155; green, 155; blue, 155 }  ,fill opacity=1 ][line width=0.75]  (362,211.5) .. controls (362,207.39) and (365.33,204.06) .. (369.43,204.06) .. controls (373.53,204.06) and (376.86,207.39) .. (376.86,211.5) .. controls (376.86,215.6) and (373.53,218.93) .. (369.43,218.93) .. controls (365.33,218.93) and (362,215.6) .. (362,211.5) -- cycle ;
\draw  [draw opacity=0][fill={rgb, 255:red, 155; green, 155; blue, 155}  ,fill opacity=1 ][line width=0.75]  (319.61,153.67) .. controls (319.61,149.56) and (322.94,146.24) .. (327.04,146.24) .. controls (331.15,146.24) and (334.47,149.56) .. (334.47,153.67) .. controls (334.47,157.77) and (331.15,161.1) .. (327.04,161.1) .. controls (322.94,161.1) and (319.61,157.77) .. (319.61,153.67) -- cycle ;
\draw  [draw opacity=0][fill={rgb, 255:red, 155; green, 155; blue, 155 }  ,fill opacity=1 ][line width=0.75]  (395.09,160.98) .. controls (395.09,156.88) and (398.42,153.55) .. (402.52,153.55) .. controls (406.62,153.55) and (409.95,156.88) .. (409.95,160.98) .. controls (409.95,165.09) and (406.62,168.41) .. (402.52,168.41) .. controls (398.42,168.41) and (395.09,165.09) .. (395.09,160.98) -- cycle ;
\draw  [draw opacity=0][fill={rgb, 255:red, 155; green, 155; blue, 155 }  ,fill opacity=1 ][line width=0.75]  (413.28,204.89) .. controls (413.28,200.78) and (416.6,197.46) .. (420.71,197.46) .. controls (424.81,197.46) and (428.14,200.78) .. (428.14,204.89) .. controls (428.14,208.99) and (424.81,212.32) .. (420.71,212.32) .. controls (416.6,212.32) and (413.28,208.99) .. (413.28,204.89) -- cycle ;
\draw  [draw opacity=0][fill={rgb, 255:red, 155; green, 155; blue, 155 }  ,fill opacity=1 ][line width=0.75]  (396.44,181.51) .. controls (396.44,177.4) and (399.76,174.08) .. (403.87,174.08) .. controls (407.97,174.08) and (411.3,177.4) .. (411.3,181.51) .. controls (411.3,185.61) and (407.97,188.94) .. (403.87,188.94) .. controls (399.76,188.94) and (396.44,185.61) .. (396.44,181.51) -- cycle ;
\draw  [draw opacity=0][fill={rgb, 255:red, 255; green, 0; blue, 0 }  ,fill opacity=1 ][line width=0.75]  (388.46,142.14) .. controls (388.46,138.04) and (391.78,134.71) .. (395.89,134.71) .. controls (399.99,134.71) and (403.32,138.04) .. (403.32,142.14) .. controls (403.32,146.25) and (399.99,149.57) .. (395.89,149.57) .. controls (391.78,149.57) and (388.46,146.25) .. (388.46,142.14) -- cycle ;
\draw  [draw opacity=0][fill={rgb, 255:red, 255; green, 0; blue, 0}  ,fill opacity=1 ][line width=0.75]  (431.67,164.06) .. controls (431.67,159.96) and (435,156.63) .. (439.1,156.63) .. controls (443.21,156.63) and (446.53,159.96) .. (446.53,164.06) .. controls (446.53,168.17) and (443.21,171.5) .. (439.1,171.5) .. controls (435,171.5) and (431.67,168.17) .. (431.67,164.06) -- cycle ;
\draw  [draw opacity=0][fill={rgb, 255:red, 255; green, 0; blue, 0 }  ,fill opacity=1 ][line width=0.75]  (446.71,153.58) .. controls (446.71,149.47) and (450.03,146.14) .. (454.14,146.14) .. controls (458.24,146.14) and (461.57,149.47) .. (461.57,153.58) .. controls (461.57,157.68) and (458.24,161.01) .. (454.14,161.01) .. controls (450.03,161.01) and (446.71,157.68) .. (446.71,153.58) -- cycle ;
\end{tikzpicture}
}}}\hfill
\subfigure[POLSKA ($12$ nodes, $36$ links)]{\makebox[.31\linewidth][c]{\resizebox{.20\linewidth}{!}{%
\tikzset{every picture/.style={line width=0.55pt}}
\begin{tikzpicture}[x=0.75pt,y=0.75pt,yscale=-0.8,xscale=0.8]
\draw [line width=0.75]    (295.92,141.4) -- (340.27,182.39) ;
\draw [line width=0.75]    (295.92,141.4) -- (324.34,109.05) ;
\draw [line width=0.75]    (340.27,182.39) -- (361.52,153.97) ;
\draw [line width=0.75]    (324.34,109.05) -- (361.52,153.97) ;
\draw [line width=0.75]    (361.52,153.97) -- (419.41,191.28) ;
\draw [line width=0.75]    (376.41,109.15) -- (419.41,191.28) ;
\draw [line width=0.75]    (461.02,155.28) -- (419.41,191.28) ;
\draw [line width=0.75]    (324.34,109.05) -- (376.41,109.15) ;
\draw [line width=0.75]    (342.44,233.46) -- (340.27,182.39) ;
\draw [line width=0.75]    (398.7,276.28) -- (439.89,276.07) ;
\draw [line width=0.75]    (394.24,208.89) -- (342.44,233.46) ;
\draw [line width=0.75]    (419.41,191.28) -- (398.7,276.28) ;
\draw [line width=0.75]    (439.89,276.07) -- (461.02,155.28) ;
\draw [line width=0.75]    (376.41,109.15) -- (461.02,155.28) ;
\draw [line width=0.75]    (394.24,208.89) -- (419.41,191.28) ;
\draw  [draw opacity=0][fill={rgb, 255:red, 155; green, 155; blue, 155}  ,fill opacity=1 ][line width=0.75]  (289.37,141.4) .. controls (289.37,137.79) and (292.31,134.86) .. (295.92,134.86) .. controls (299.54,134.86) and (302.47,137.79) .. (302.47,141.4) .. controls (302.47,145.02) and (299.54,147.95) .. (295.92,147.95) .. controls (292.31,147.95) and (289.37,145.02) .. (289.37,141.4) -- cycle ;
\draw  [draw opacity=0][fill={rgb, 255:red, 255; green, 0; blue, 0}  ,fill opacity=1 ][line width=0.75]  (333.72,182.39) .. controls (333.72,178.77) and (336.65,175.84) .. (340.27,175.84) .. controls (343.89,175.84) and (346.82,178.77) .. (346.82,182.39) .. controls (346.82,186) and (343.89,188.93) .. (340.27,188.93) .. controls (336.65,188.93) and (333.72,186) .. (333.72,182.39) -- cycle ;
\draw  [draw opacity=0][fill={rgb, 255:red, 155; green, 155; blue, 155}  ,fill opacity=1 ][line width=0.75]  (354.98,153.97) .. controls (354.98,150.36) and (357.91,147.43) .. (361.52,147.43) .. controls (365.14,147.43) and (368.07,150.36) .. (368.07,153.97) .. controls (368.07,157.59) and (365.14,160.52) .. (361.52,160.52) .. controls (357.91,160.52) and (354.98,157.59) .. (354.98,153.97) -- cycle ;
\draw  [draw opacity=0][fill={rgb, 255:red, 255; green, 0; blue, 0 }  ,fill opacity=1 ][line width=0.75]  (412.86,191.28) .. controls (412.86,187.66) and (415.79,184.73) .. (419.41,184.73) .. controls (423.02,184.73) and (425.95,187.66) .. (425.95,191.28) .. controls (425.95,194.89) and (423.02,197.82) .. (419.41,197.82) .. controls (415.79,197.82) and (412.86,194.89) .. (412.86,191.28) -- cycle ;
\draw  [draw opacity=0][fill={rgb, 255:red, 155; green, 155; blue, 155 }  ,fill opacity=1 ][line width=0.75]  (433.34,276.07) .. controls (433.34,272.46) and (436.27,269.53) .. (439.89,269.53) .. controls (443.5,269.53) and (446.43,272.46) .. (446.43,276.07) .. controls (446.43,279.69) and (443.5,282.62) .. (439.89,282.62) .. controls (436.27,282.62) and (433.34,279.69) .. (433.34,276.07) -- cycle ;
\draw  [draw opacity=0][fill={rgb, 255:red, 155; green, 155; blue, 155 }  ,fill opacity=1 ][line width=0.75]  (369.87,109.15) .. controls (369.87,105.53) and (372.8,102.6) .. (376.41,102.6) .. controls (380.03,102.6) and (382.96,105.53) .. (382.96,109.15) .. controls (382.96,112.76) and (380.03,115.69) .. (376.41,115.69) .. controls (372.8,115.69) and (369.87,112.76) .. (369.87,109.15) -- cycle ;
\draw  [draw opacity=0][fill={rgb, 255:red, 155; green, 155; blue, 155 }  ,fill opacity=1 ][line width=0.75]  (317.8,109.05) .. controls (317.8,105.43) and (320.73,102.5) .. (324.34,102.5) .. controls (327.96,102.5) and (330.89,105.43) .. (330.89,109.05) .. controls (330.89,112.66) and (327.96,115.59) .. (324.34,115.59) .. controls (320.73,115.59) and (317.8,112.66) .. (317.8,109.05) -- cycle ;
\draw  [draw opacity=0][fill={rgb, 255:red, 155; green, 155; blue, 155}  ,fill opacity=1 ][line width=0.75]  (454.47,155.28) .. controls (454.47,151.66) and (457.4,148.73) .. (461.02,148.73) .. controls (464.64,148.73) and (467.57,151.66) .. (467.57,155.28) .. controls (467.57,158.89) and (464.64,161.83) .. (461.02,161.83) .. controls (457.4,161.83) and (454.47,158.89) .. (454.47,155.28) -- cycle ;
\draw [line width=0.75]    (378.76,264.56) -- (394.24,208.89) ;
\draw  [draw opacity=0][fill={rgb, 255:red, 255; green, 0; blue, 0 }  ,fill opacity=1 ][line width=0.75]  (387.69,208.89) .. controls (387.69,205.28) and (390.63,202.35) .. (394.24,202.35) .. controls (397.86,202.35) and (400.79,205.28) .. (400.79,208.89) .. controls (400.79,212.51) and (397.86,215.44) .. (394.24,215.44) .. controls (390.63,215.44) and (387.69,212.51) .. (387.69,208.89) -- cycle ;
\draw [line width=0.75]    (378.76,264.56) -- (398.7,276.28) ;
\draw [line width=0.75]    (342.44,233.46) -- (378.76,264.56) ;
\draw  [draw opacity=0][fill={rgb, 255:red, 155; green, 155; blue, 155 }  ,fill opacity=1 ][line width=0.75]  (335.89,233.46) .. controls (335.89,229.85) and (338.83,226.92) .. (342.44,226.92) .. controls (346.06,226.92) and (348.99,229.85) .. (348.99,233.46) .. controls (348.99,237.08) and (346.06,240.01) .. (342.44,240.01) .. controls (338.83,240.01) and (335.89,237.08) .. (335.89,233.46) -- cycle ;
\draw  [draw opacity=0][fill={rgb, 255:red, 155; green, 155; blue, 155 }  ,fill opacity=1 ][line width=0.75]  (372.21,264.56) .. controls (372.21,260.94) and (375.14,258.01) .. (378.76,258.01) .. controls (382.37,258.01) and (385.3,260.94) .. (385.3,264.56) .. controls (385.3,268.17) and (382.37,271.11) .. (378.76,271.11) .. controls (375.14,271.11) and (372.21,268.17) .. (372.21,264.56) -- cycle ;
\draw  [draw opacity=0][fill={rgb, 255:red, 255; green, 0; blue, 0 }  ,fill opacity=1 ][line width=0.75]  (392.15,276.28) .. controls (392.15,272.66) and (395.08,269.73) .. (398.7,269.73) .. controls (402.32,269.73) and (405.25,272.66) .. (405.25,276.28) .. controls (405.25,279.89) and (402.32,282.82) .. (398.7,282.82) .. controls (395.08,282.82) and (392.15,279.89) .. (392.15,276.28) -- cycle ;
\end{tikzpicture}
}}}\hfill
\subfigure[ATLANTA ($15$ nodes, $44$ links)]{\makebox[.31\linewidth][c]{\resizebox{.20\linewidth}{!}{%
\tikzset{every picture/.style={line width=0.75pt}}
\begin{tikzpicture}[scale=\textwidth/22cm,x=0.75pt,y=0.75pt,yscale=-0.8,xscale=0.8]
\draw [color={rgb, 255:red, 0; green, 0; blue, 0 }  ,draw opacity=1 ][line width=0.75]    (269.88,35.63) -- (291.75,75.75) ;
\draw [color={rgb, 255:red, 0; green, 0; blue, 0 }  ,draw opacity=1 ][line width=0.75]    (269.88,35.63) -- (230.88,61.63) ;
\draw [color={rgb, 255:red, 0; green, 0; blue, 0 }  ,draw opacity=1 ][line width=0.75]    (245.88,94.63) -- (230.88,61.63) ;
\draw [color={rgb, 255:red, 0; green, 0; blue, 0 }  ,draw opacity=1 ][line width=0.75]    (296.88,81.63) -- (230.88,61.63) ;
\draw [color={rgb, 255:red, 0; green, 0; blue, 0 }  ,draw opacity=1 ][line width=0.75]    (211.88,136.63) -- (245.88,94.63) ;
\draw [color={rgb, 255:red, 0; green, 0; blue, 0 }  ,draw opacity=1 ][line width=0.75]    (211.88,136.63) -- (193.88,170.63) ;
\draw [color={rgb, 255:red, 0; green, 0; blue, 0 }  ,draw opacity=1 ][line width=0.75]    (256.88,199.63) -- (193.88,170.63) ;
\draw [color={rgb, 255:red, 0; green, 0; blue, 0 }  ,draw opacity=1 ][line width=0.75]    (256.88,199.63) -- (211.88,136.63) ;
\draw [color={rgb, 255:red, 0; green, 0; blue, 0 }  ,draw opacity=1 ][line width=0.75]    (305.88,161.63) -- (256.88,199.63) ;
\draw [color={rgb, 255:red, 0; green, 0; blue, 0 }  ,draw opacity=1 ][line width=0.75]    (280.88,122.63) -- (305.88,161.63) ;
\draw [color={rgb, 255:red, 0; green, 0; blue, 0 }  ,draw opacity=1 ][line width=0.75]    (245.88,94.63) -- (280.88,122.63) ;
\draw [color={rgb, 255:red, 0; green, 0; blue, 0 }  ,draw opacity=1 ][line width=0.75]    (320.88,103.63) -- (280.88,122.63) ;
\draw [color={rgb, 255:red, 0; green, 0; blue, 0 }  ,draw opacity=1 ][line width=0.75]    (296.88,81.63) -- (320.88,103.63) ;
\draw [color={rgb, 255:red, 0; green, 0; blue, 0 }  ,draw opacity=1 ][line width=0.75]    (296.88,81.63) -- (349.88,53.63) ;
\draw [color={rgb, 255:red, 0; green, 0; blue, 0 }  ,draw opacity=1 ][line width=0.75]    (349.88,53.63) -- (320.88,103.63) ;
\draw [color={rgb, 255:red, 0; green, 0; blue, 0 }  ,draw opacity=1 ][line width=0.75]    (320.88,103.63) -- (367.88,131.63) ;
\draw [color={rgb, 255:red, 0; green, 0; blue, 0 }  ,draw opacity=1 ][line width=0.75]    (367.88,131.63) -- (343.88,145.63) ;
\draw [color={rgb, 255:red, 0; green, 0; blue, 0 }  ,draw opacity=1 ][line width=0.75]    (343.88,145.63) -- (305.88,161.63) ;
\draw [color={rgb, 255:red, 0; green, 0; blue, 0 }  ,draw opacity=1 ][line width=0.75]    (305.88,161.63) -- (299.88,205.63) ;
\draw [color={rgb, 255:red, 0; green, 0; blue, 0 }  ,draw opacity=1 ][line width=0.75]    (348.88,208.63) -- (299.88,205.63) ;
\draw [color={rgb, 255:red, 0; green, 0; blue, 0 }  ,draw opacity=1 ][line width=0.75]    (343.88,145.63) -- (348.88,208.63) ;
\draw [color={rgb, 255:red, 0; green, 0; blue, 0 }  ,draw opacity=1 ][line width=0.75]    (367.88,131.63) -- (348.88,208.63) ;
\draw  [draw opacity=0][fill={rgb, 255:red, 155; green, 155; blue, 155 }  ,fill opacity=1 ][line width=0.75]  (222.74,61.63) .. controls (222.74,57.13) and (226.39,53.49) .. (230.88,53.49) .. controls (235.37,53.49) and (239.01,57.13) .. (239.01,61.63) .. controls (239.01,66.12) and (235.37,69.76) .. (230.88,69.76) .. controls (226.39,69.76) and (222.74,66.12) .. (222.74,61.63) -- cycle ;
\draw  [draw opacity=0][fill={rgb, 255:red, 155; green, 155; blue, 155 }  ,fill opacity=1 ][line width=0.75]  (261.74,35.63) .. controls (261.74,31.13) and (265.39,27.49) .. (269.88,27.49) .. controls (274.37,27.49) and (278.01,31.13) .. (278.01,35.63) .. controls (278.01,40.12) and (274.37,43.76) .. (269.88,43.76) .. controls (265.39,43.76) and (261.74,40.12) .. (261.74,35.63) -- cycle ;
\draw  [draw opacity=0][fill={rgb, 255:red, 155; green, 155; blue, 155 }  ,fill opacity=1 ][line width=0.75]  (288.74,81.63) .. controls (288.74,77.13) and (292.39,73.49) .. (296.88,73.49) .. controls (301.37,73.49) and (305.01,77.13) .. (305.01,81.63) .. controls (305.01,86.12) and (301.37,89.76) .. (296.88,89.76) .. controls (292.39,89.76) and (288.74,86.12) .. (288.74,81.63) -- cycle ;
\draw  [draw opacity=0][fill={rgb, 255:red, 155; green, 155; blue, 155 }  ,fill opacity=1 ][line width=0.75]  (341.74,53.63) .. controls (341.74,49.13) and (345.39,45.49) .. (349.88,45.49) .. controls (354.37,45.49) and (358.01,49.13) .. (358.01,53.63) .. controls (358.01,58.12) and (354.37,61.76) .. (349.88,61.76) .. controls (345.39,61.76) and (341.74,58.12) .. (341.74,53.63) -- cycle ;
\draw  [draw opacity=0][fill={rgb, 255:red, 255; green, 0; blue, 0 }  ,fill opacity=1 ][line width=0.75]  (312.74,103.63) .. controls (312.74,99.13) and (316.39,95.49) .. (320.88,95.49) .. controls (325.37,95.49) and (329.01,99.13) .. (329.01,103.63) .. controls (329.01,108.12) and (325.37,111.76) .. (320.88,111.76) .. controls (316.39,111.76) and (312.74,108.12) .. (312.74,103.63) -- cycle ;
\draw  [draw opacity=0][fill={rgb, 255:red, 155; green, 155; blue, 155 }  ,fill opacity=1 ][line width=0.75]  (237.74,94.63) .. controls (237.74,90.13) and (241.39,86.49) .. (245.88,86.49) .. controls (250.37,86.49) and (254.01,90.13) .. (254.01,94.63) .. controls (254.01,99.12) and (250.37,102.76) .. (245.88,102.76) .. controls (241.39,102.76) and (237.74,99.12) .. (237.74,94.63) -- cycle ;
\draw  [draw opacity=0][fill={rgb, 255:red, 255; green, 0; blue, 0 }  ,fill opacity=1 ][line width=0.75]  (272.74,122.63) .. controls (272.74,118.13) and (276.39,114.49) .. (280.88,114.49) .. controls (285.37,114.49) and (289.01,118.13) .. (289.01,122.63) .. controls (289.01,127.12) and (285.37,130.76) .. (280.88,130.76) .. controls (276.39,130.76) and (272.74,127.12) .. (272.74,122.63) -- cycle ;
\draw  [draw opacity=0][fill={rgb, 255:red, 155; green, 155; blue, 155 }  ,fill opacity=1 ][line width=0.75]  (359.74,131.63) .. controls (359.74,127.13) and (363.39,123.49) .. (367.88,123.49) .. controls (372.37,123.49) and (376.01,127.13) .. (376.01,131.63) .. controls (376.01,136.12) and (372.37,139.76) .. (367.88,139.76) .. controls (363.39,139.76) and (359.74,136.12) .. (359.74,131.63) -- cycle ;
\draw  [draw opacity=0][fill={rgb, 255:red, 255; green, 0; blue, 0 }  ,fill opacity=1 ][line width=0.75]  (297.74,161.63) .. controls (297.74,157.13) and (301.39,153.49) .. (305.88,153.49) .. controls (310.37,153.49) and (314.01,157.13) .. (314.01,161.63) .. controls (314.01,166.12) and (310.37,169.76) .. (305.88,169.76) .. controls (301.39,169.76) and (297.74,166.12) .. (297.74,161.63) -- cycle ;
\draw  [draw opacity=0][fill={rgb, 255:red, 155; green, 155; blue, 155 }  ,fill opacity=1 ][line width=0.75]  (203.74,136.63) .. controls (203.74,132.13) and (207.39,128.49) .. (211.88,128.49) .. controls (216.37,128.49) and (220.01,132.13) .. (220.01,136.63) .. controls (220.01,141.12) and (216.37,144.76) .. (211.88,144.76) .. controls (207.39,144.76) and (203.74,141.12) .. (203.74,136.63) -- cycle ;
\draw  [draw opacity=0][fill={rgb, 255:red, 155; green, 155; blue, 155 }  ,fill opacity=1 ][line width=0.75]  (185.74,170.63) .. controls (185.74,166.13) and (189.39,162.49) .. (193.88,162.49) .. controls (198.37,162.49) and (202.01,166.13) .. (202.01,170.63) .. controls (202.01,175.12) and (198.37,178.76) .. (193.88,178.76) .. controls (189.39,178.76) and (185.74,175.12) .. (185.74,170.63) -- cycle ;
\draw  [draw opacity=0][fill={rgb, 255:red, 155; green, 155; blue, 155 }  ,fill opacity=1 ][line width=0.75]  (248.74,199.63) .. controls (248.74,195.13) and (252.39,191.49) .. (256.88,191.49) .. controls (261.37,191.49) and (265.01,195.13) .. (265.01,199.63) .. controls (265.01,204.12) and (261.37,207.76) .. (256.88,207.76) .. controls (252.39,207.76) and (248.74,204.12) .. (248.74,199.63) -- cycle ;
\draw  [draw opacity=0][fill={rgb, 255:red, 155; green, 155; blue, 155 }  ,fill opacity=1 ][line width=0.75]  (291.74,205.63) .. controls (291.74,201.13) and (295.39,197.49) .. (299.88,197.49) .. controls (304.37,197.49) and (308.01,201.13) .. (308.01,205.63) .. controls (308.01,210.12) and (304.37,213.76) .. (299.88,213.76) .. controls (295.39,213.76) and (291.74,210.12) .. (291.74,205.63) -- cycle ;
\draw  [draw opacity=0][fill={rgb, 255:red, 155; green, 155; blue, 155 }  ,fill opacity=1 ][line width=0.75]  (340.74,208.63) .. controls (340.74,204.13) and (344.39,200.49) .. (348.88,200.49) .. controls (353.37,200.49) and (357.01,204.13) .. (357.01,208.63) .. controls (357.01,213.12) and (353.37,216.76) .. (348.88,216.76) .. controls (344.39,216.76) and (340.74,213.12) .. (340.74,208.63) -- cycle ;
\draw  [draw opacity=0][fill={rgb, 255:red, 255; green, 0; blue, 0 }  ,fill opacity=1 ][line width=0.75]  (335.74,145.63) .. controls (335.74,141.13) and (339.39,137.49) .. (343.88,137.49) .. controls (348.37,137.49) and (352.01,141.13) .. (352.01,145.63) .. controls (352.01,150.12) and (348.37,153.76) .. (343.88,153.76) .. controls (339.39,153.76) and (335.74,150.12) .. (335.74,145.63) -- cycle ;
\end{tikzpicture}
}}}
\caption{SNDlib networks. Red nodes indicate the four traffic centers on each network.}\label{fig:network-topologies}
\end{figure}

\paragraph{Out-of-sample evaluation.}
We first test whether continuous routing can meet $H_{\xival}$. An upper bound on service below $H_{\xival}$ or infeasibility at the target certifies failure. A rounded flow certifies service only if it satisfies all binary RWA constraints. We solve the binary model in the remaining cases. All tests were resolved. We use pointwise $95\%$ Wilson confidence intervals for individual designs based on $2{,}000$ test scenarios each.

Across the $465$ final \saalp{} designs in Sections~\ref{sec:udnud} and~\ref{sec:traffic-concentration}, continuous routing failed $67{,}001$ of $930{,}000$ tests. Requiring integer routing added $64$ failures across $50$ designs, at most three per design ($0.15$ percentage points).

For the non-uniform ABILENE designs in Table~\ref{tab:udnud}, mean test reliability rose from $89.27\%$ to $93.36\%$ as the training sample size increased from $300$ to $1{,}000$ scenarios. All $60$ designs fell short of the $95\%$ target, including the four proven optimal. The confidence intervals lay entirely below target for $55$ designs, including $12$ of $15$ trained on $1{,}000$ scenarios. Even under continuous routing, all but four of the $10{,}038$ test failures persisted.

\subsection{Pooling and Cross-Scenario Transfer}\label{app:transfer-check}
Relative to wavelength-indexed pair flows, pooling and grouping reduced the total number of Phase~I flow and delivery variables across scenarios by $91.5\%$--$97.9\%$ over the $330$ distinct training samples used by the two-phase algorithm.

For the $45$ ABILENE instances in Table~\ref{tab:algorithm-performance}, we computed the LP relaxation bound of~\eqref{eq:count-master} using source grouping and the scaled requirements of Section~\ref{sec:strength}. Imposing integer link counts and binary discard decisions raised the mean bound from $154.46$ to $175.56$ channels. Averaging the percentage increase over each instance's LP bound yielded $10.31\%$, $14.08\%$, and $16.67\%$ for $50$, $100$, and $200$ scenarios, respectively.

For the $377$ placements tested by \textsf{Full}, the metric screen reduced pooled LP checks from $38{,}900$ to $24{,}250$. Holding these placements fixed, applying each price to all scenarios instead of only those that generated it revealed additional failures for $35$ placements but changed no rejection decision.

To isolate the effect of transfer on move selection, we repeated the search over the same costs, restricting each price to its generating scenarios only when ranking moves. Both searches applied the same metric screen across all scenarios and carried their own counts forward. In $377$ comparisons matched by instance and cost, $194$ placements were feasible under pooling with transfer and $30$ without. These feasible placements spanned $38$ and seven instances, respectively.

In Figure~\ref{fig:theory-diagnostics}, for $y=y(U)$, panel~(a) separates the $|F^{\mathrm{pool}}(y)|$ failures under pooling from the $|F(U)\setminus F^{\mathrm{pool}}(y)|$ additional failures after wavelength assignment, while panel~(b) reports total failures $|F(U)|$ after \greedy{}.

\subsection{The Cost of the Prefix Restriction}\label{app:prefix-test}
For each of the $45$ ABILENE samples in Table~\ref{tab:algorithm-performance}, let $C^{\mathrm{best}}$ denote the lowest design cost across the six methods. We test whether a feasible prefix design can match or improve on this cost. Retained scenarios require full service. At nonnegative channel prices $a$, each request costs at least the shortest-path distance minimized over wavelengths. Weighting~\eqref{eq:conflict} by $a$ and summing gives
\[
 a^\top U\ge b_{\xival}(a):=\sum_{(s,d)\in\SD(\xival)}\DnewSAA
       \min_{\wavelength\in\waveSet}d_{a_{\cdot,\wavelength}}(s,d)
 \qquad\text{if }z_{\xival}=0,
\]
where $d_{a_{\cdot,\wavelength}}$ uses the prices of wavelength $\wavelength$ on $\Graph$. Since at most $K$ scenarios are discarded, $a^\top U\ge t$ for the $(K+1)$st largest threshold $t$. For distinct scenarios $\xival_i$ with $t_i=b_{\xival_i}(a)$ and $t_1\ge\cdots\ge t_r\ge t_{r+1}=t$,
\[
 a^\top U+\sum_{i=1}^r(t_i-t_{i+1})z_{\xival_i}\ge t_1.
\]
If $\xival_j$ is the first listed scenario retained, $a^\top U\ge t_j$ and preceding terms sum to $t_1-t_j$. If all are discarded, the sum is $t_1-t$ and $a^\top U\ge t$ suffices.

We imposed $c(U)\le C^{\mathrm{best}}$, retained binary $(U,z)$, the prefix constraints, and the discard budget, and replaced routing constraints by a finite collection of these inequalities. Phase~I supplied prices common to all wavelengths. For a trial prefix design $\hat U$ and retained scenario $\xival$, we used a pricing LP to seek wavelength-specific prices $0\le a\le\mathbf1$ and pair prices $0\le\rho\le\mathbf1$ satisfying
\[
 a^\top\hat U<\sum_{(s,d)\in\SD(\xival)}\DnewSAA \rho_{sd},
 \qquad
 \rho_{sd}\le\sum_{\edge\in P}a_{\edge,\wavelength}
 \quad\forall\,(s,d),P,\wavelength,
\]
where $P$ ranges over all simple directed $s$--$d$ paths in $\Graph$ for $(s,d)\in\SD(\xival)$. Since $\rho_{sd}\le\min_{\wavelength\in\waveSet}d_{a_{\cdot,\wavelength}}(s,d)$, such prices give $a^\top\hat U<b_{\xival}(a)$. For each price vector used in the relaxation, we recomputed the shortest-path thresholds for all scenarios.

This relaxation was infeasible on $13$, $15$, and $12$ of the $15$ samples with $50$, $100$, and $200$ scenarios, respectively, implying $\nu^{\mathrm{SAA\text{-}LP}}\le C^{\mathrm{best}}<\nu^{\mathrm{prefix}}$ in each case. Feasibility on the other five is inconclusive.

These $40$ samples include all $36$ on which $C^{\mathrm{best}}=L^{\mathrm{I}}$, with $L^{\mathrm{I}}$ from \textsf{Full}. By integrality, the prefix restriction cost at least one additional channel on each of the $40$ samples. Across all $45$, nesting thus cost at least $40$ additional channels, whereas wavelength continuity cost at most $24$, the sum of the upper bounds $C^{\mathrm{best}}-L^{\mathrm{I}}$ on $\nu^{\mathrm{SAA\text{-}LP}}-\nu^{\mathrm{pool}}$ (Section~\ref{sec:sol1}).

\subsection{Stochastic and Deterministic Uniform Dimensioning}

Each row of Table~\ref{tab:relia} covers five stochastic designs and $5|\ScenarioSet|$ per deterministic policy, counting repetitions. We draw reserves independently from the original distribution and size $W$ per expanded sample. A common larger palette preserves optimal costs (Proposition~\ref{prop:hierarchy}). The percentage differences in the table use mean stochastic capacity as the denominator. The savings in Section~\ref{sec:vos} use mean $+20$ capacity.

\begin{table}[htbp]
\centering\footnotesize
\caption{Uniform dimensioning on ABILENE\@. Parentheses give population standard deviations of test reliability (points) and signed differences in mean capacity relative to \usaalp{} (\%).}\label{tab:relia}\label{tab:usewav}
\setlength{\tabcolsep}{2.6pt}
\renewcommand{\arraystretch}{0.94}
\scalebox{0.96}{%
\begin{tabular}{@{}rr cccc cccc@{}}
\toprule
 & & \multicolumn{4}{c}{Test reliability (\%)} & \multicolumn{4}{c}{Installed capacity (channels)} \\
\cmidrule(lr){3-6}\cmidrule(lr){7-10}
$N$ & $|\ScenarioSet|$ & \usaalp{} & $+0$ & $+10$ & $+20$ & \usaalp{} & $+0$ & $+10$ & $+20$ \\
\midrule
30 & 100 & 97.95 (0.0) & 64.89 (26.7) & 93.21 (10.7) & 99.29 (1.9) & 210 & 165.8 ($-21.1$) & 210.7 ($+0.3$) & 255.0 ($+21.4$) \\
30 & 200 & 97.95 (0.0) & 65.38 (26.6) & 92.67 (11.4) & 99.16 (2.6) & 210 & 165.8 ($-21.0$) & 208.8 ($-0.6$) & 253.2 ($+20.6$) \\
30 & 400 & 97.95 (0.0) & 65.44 (25.6) & 93.43 (10.2) & 99.23 (2.1) & 210 & 165.7 ($-21.1$) & 210.1 ($+0.04$) & 252.9 ($+20.4$) \\
40 & 100 & 96.10 (3.1) & 64.25 (26.1) & 90.84 (11.9) & 98.52 (3.1) & 258 & 209.5 ($-18.8$) & 251.8 ($-2.4$) & 295.8 ($+14.7$) \\
40 & 200 & 97.35 (2.5) & 65.05 (26.1) & 90.68 (12.6) & 98.50 (3.2) & 264 & 210.8 ($-20.1$) & 253.3 ($-4.0$) & 296.3 ($+12.2$) \\
40 & 400 & 98.60 (0.0) & 64.59 (26.6) & 90.69 (12.7) & 98.48 (3.3) & 270 & 210.5 ($-22.1$) & 253.3 ($-6.2$) & 296.6 ($+9.8$) \\
50 & 100 & 96.60 (2.1) & 62.52 (26.1) & 88.12 (14.8) & 97.20 (5.1) & 312 & 253.0 ($-18.9$) & 296.1 ($-5.1$) & 336.3 ($+7.8$) \\
50 & 200 & 96.60 (2.1) & 63.17 (25.5) & 88.86 (13.4) & 97.56 (5.2) & 312 & 253.8 ($-18.7$) & 298.1 ($-4.5$) & 341.4 ($+9.4$) \\
50 & 400 & 95.75 (1.7) & 62.83 (26.4) & 88.38 (14.2) & 97.52 (4.7) & 306 & 253.5 ($-17.2$) & 297.7 ($-2.7$) & 340.4 ($+11.2$) \\
\bottomrule
\end{tabular}}
\end{table}

\FloatBarrier{}
\subsection{Minimum-Hop Routing Benchmark}\label{app:shortest-path-benchmark}

\paragraph{Benchmark formulation.}
We restrict routing in \saalp{} to minimum-hop paths in $\Graph$, allowing all equally short alternatives. Let $\mathcal R_{\xival}^{\mathrm{SP}}(U,z_{\xival})$ denote~\eqref{eq:fixed-layout-certificate} with service target $H_{\xival}(1-z_{\xival})$ and all minimum-hop $s$--$d$ paths in $\Graph$ on each wavelength, with channel constraints enforcing availability. For $H_{\xival}=N$ and $K=35$, the benchmark is
\begin{equation}\label{eq:shortest-path-benchmark}
 \min_{U,z,\eta}\left\{c(U):\;
   \sum_{\xival\in\ScenarioSet}z_{\xival}\le K,\quad
   \eta_{\xival}\in\mathcal R_{\xival}^{\mathrm{SP}}(U,z_{\xival})\ \ \forall\,\xival\in\ScenarioSet\right\},
\end{equation}
with binary $U,z$ and continuous path flows.

\paragraph{Certifying optimality.}
We adapt the link-price inequalities of Section~\ref{sec:construct} to minimum-hop routing. For nonnegative link prices $h$, let $B_{\xival}^{\mathrm{SP}}(h)$ be the sum, over all requests in scenario $\xival$, of the minimum price of a minimum-hop path for each request. Weighting the capacity constraints by $h$ gives
\[
 h^\top y\ge B_{\xival}^{\mathrm{SP}}(h)(1-z_{\xival}).
\]
Minimizing total capacity over integer link counts and binary discard decisions subject to the discard budget and a finite collection of these inequalities gives a lower bound on~\eqref{eq:shortest-path-benchmark}. We seek matching designs by exchanging installed and unused wavelengths on individual links and checking integer routing feasibility.

Integer routings attained this bound on $14$ samples. On the remaining sample (at $N=30$), a single placement of $180$ channels attained the bound under pooling, serving $665$ scenarios. We added a common binary design $U$ with $y(U)=y$ and imposed the continuous routing constraints of~\eqref{eq:shortest-path-benchmark} for just three scenarios, leaving their discard decisions free. This raised the lower bound to $181$, attained by an integer routing solution. Thus, continuous and integer minimum-hop routing yielded identical optimal costs on all $15$ samples.

For Table~\ref{tab:vrwa}, we evaluate all designs under flexible integer RWA on the same $2{,}000$ test scenarios per traffic volume. The flexible designs are the non-uniform ABILENE designs at $5\%$ and $1\%$ risk in Table~\ref{tab:risk-sensitivity}.

\begin{table}[htbp]
\centering\footnotesize
\caption{ABILENE, $700$ scenarios. Mean capacity, test reliability (\%), and paired capacity savings (\%) relative to minimum-hop planning at $5\%$ risk.}\label{tab:vrwa}
\setlength{\tabcolsep}{3.4pt}
\renewcommand{\arraystretch}{0.94}
\scalebox{0.96}{%
\begin{tabular}{@{}r rr rrr rrr@{}}
\toprule
 & \multicolumn{2}{c}{Minimum-hop, $5\%$} & \multicolumn{3}{c}{Flexible, $5\%$} & \multicolumn{3}{c}{Flexible, $1\%$} \\
\cmidrule(lr){2-3}\cmidrule(lr){4-6}\cmidrule(lr){7-9}
$N$ & Cap. & Rel. & Cap. & Rel. & Saving & Cap. & Rel. & Saving \\
\midrule
30 & 183.0 & 98.65 & 152.4 & 93.70 & 16.70 & 164.0 & 97.49 & 10.34 \\
40 & 221.0 & 97.79 & 187.6 & 92.41 & 15.11 & 199.6 & 96.31 & 9.69 \\
50 & 260.0 & 98.53 & 223.8 & 93.26 & 13.92 & 237.6 & 96.67 & 8.61 \\
\midrule
All & 221.3 & 98.32 & 187.9 & 93.12 & 15.25 & 200.4 & 96.82 & 9.55 \\
\bottomrule
\end{tabular}}
\end{table}

\subsection{Sensitivity to Service Requirements and Traffic Concentration}\label{app:traffic-concentration}

Usage is installed capacity divided by the product of the directed link count and the network's largest palette size in the study. For ABILENE, POLSKA, and ATLANTA, the denominators are $(390,288,440)$ for risk, $(420,288,484)$ for blocking, and $(450,288,440)$ for concentration. Tables~\ref{tab:risk-sensitivity}--\ref{tab:concentration-sensitivity} give test reliability (Rel.), usage, and gaps in percent.

\paragraph{Uniform and non-uniform designs.}
On $16$ of the $45$ samples in Table~\ref{tab:matched-reliability}, test reliability of the uniform design fell just below $95\%$ ($94.65\%$--$94.90\%$). All corresponding confidence intervals contained the target. Tightening $\thresholdccp$ from $0.05$ to $0.01$ for non-uniform designs raised test reliability by $2.45$--$5.30$ percentage points. Compared with uniform designs at $\thresholdccp=0.05$, reliability was then higher on $18$ samples, lower on $26$, and equal on one. Paired reliability differences (non-uniform minus uniform) ranged from $-4.45$ to $3.15$ percentage points.

\begin{table}[htbp]
\centering\footnotesize
\caption{Risk ($700$ scenarios, $\thresholdccpdemand=0$). Saving is the mean paired percentage reduction in capacity relative to \usaalp{} at $\thresholdccp=0.05$.}\label{tab:matched-reliability}\label{tab:risk-sensitivity}
\setlength{\tabcolsep}{3.2pt}
\renewcommand{\arraystretch}{0.91}
\scalebox{0.96}{%
\begin{tabular}{@{}lr rr rrrr rrrr rrr@{}}
\toprule
 & & \multicolumn{2}{c}{\usaalp{}} & \multicolumn{11}{c}{\saalp{}} \\
\cmidrule(lr){3-4}\cmidrule(lr){5-15}
 & & \multicolumn{2}{c}{$\thresholdccp=0.05$} & \multicolumn{4}{c}{$\thresholdccp=0.01$} & \multicolumn{4}{c}{$\thresholdccp=0.05$} & \multicolumn{3}{c}{$\thresholdccp=0.10$} \\
\cmidrule(lr){3-4}\cmidrule(lr){5-8}\cmidrule(lr){9-12}\cmidrule(lr){13-15}
Network & $N$ & Usage & Rel. & Usage & Rel. & Gap & Saving & Usage & Rel. & Gap & Saving & Usage & Rel. & Gap \\
\midrule
ABILENE & 30 & 53.85 & 98.00 & 42.05 & 97.49 & 0.48 & 21.90 & 39.08 & 93.70 & 1.83 & 27.43 & 37.28 & 88.31 & 5.22 \\
ABILENE & 40 & 69.23 & 97.90 & 51.18 & 96.31 & 0.00 & 26.07 & 48.10 & 92.41 & 1.38 & 30.52 & 46.00 & 87.38 & 6.02 \\
ABILENE & 50 & 78.46 & 95.62 & 60.92 & 96.67 & 0.34 & 22.27 & 57.38 & 93.26 & 2.23 & 26.79 & 54.92 & 88.48 & 3.93 \\
POLSKA & 30 & 50.00 & 94.90 & 45.28 & 96.86 & 0.00 & 9.44 & 42.92 & 92.65 & 3.55 & 14.17 & 41.04 & 87.65 & 6.59 \\
POLSKA & 40 & 67.50 & 96.82 & 56.25 & 97.45 & 0.00 & 15.98 & 52.78 & 93.28 & 1.97 & 21.19 & 50.90 & 88.88 & 5.59 \\
POLSKA & 50 & 85.00 & 98.61 & 65.76 & 96.29 & 0.00 & 22.34 & 62.57 & 92.61 & 2.77 & 26.11 & 60.56 & 88.19 & 6.99 \\
ATLANTA & 30 & 50.00 & 97.70 & 38.14 & 96.19 & 1.89 & 23.73 & 35.82 & 92.51 & 4.57 & 28.36 & 34.45 & 87.15 & 7.65 \\
ATLANTA & 40 & 60.00 & 96.45 & 46.82 & 96.43 & 2.42 & 21.97 & 44.32 & 93.01 & 5.12 & 26.14 & 42.55 & 88.30 & 8.86 \\
ATLANTA & 50 & 74.00 & 96.68 & 55.55 & 97.17 & 1.95 & 24.62 & 52.27 & 93.00 & 4.78 & 29.05 & 50.32 & 86.89 & 8.21 \\
\bottomrule
\end{tabular}}
\end{table}

\paragraph{Service requirements.}
The risk and blocking studies use separate samples, matched across levels within each study. On each matched sample, the saving at optimality satisfies $\nu_{\mathrm{tight}}-\nu_{\mathrm{loose}}\ge L^{\mathrm{II}}_{\mathrm{tight}}-C_{\mathrm{loose}}$. The bound is inconclusive on $18$ samples when raising $\thresholdccp$ from $0.05$ to $0.10$. Raising $\thresholdccpdemand$ from $0$ to $0.05$ and then to $0.10$ saves at least two channels and one more, respectively, on every sample despite the final mean gap of $8.38\%$.

\begin{table}[htbp]
\centering\footnotesize
\caption{Blocking ($700$ scenarios, $\thresholdccp=0.05$). Test reliability uses each row's tolerance.}\label{tab:blocking-sensitivity}
\setlength{\tabcolsep}{3.8pt}
\renewcommand{\arraystretch}{0.88}
\scalebox{0.96}{%
\begin{tabular}{rr rrr rrr rrr}
\toprule
 & & \multicolumn{3}{c}{ABILENE} & \multicolumn{3}{c}{POLSKA} & \multicolumn{3}{c}{ATLANTA} \\
\cmidrule(lr){3-5}\cmidrule(lr){6-8}\cmidrule(lr){9-11}
$N$ & $\thresholdccpdemand$ & Rel. & Usage & Gap & Rel. & Usage & Gap & Rel. & Usage & Gap \\
\midrule
30 & 0.00 & 93.64 & 36.24 & 1.57 & 92.11 & 42.57 & 3.59 & 93.76 & 33.18 & 5.85 \\
30 & 0.05 & 93.31 & 33.24 & 2.72 & 92.27 & 39.65 & 5.95 & 93.67 & 30.66 & 6.74 \\
30 & 0.10 & 93.49 & 27.95 & 5.28 & 93.46 & 34.79 & 9.38 & 93.84 & 26.07 & 9.82 \\
40 & 0.00 & 92.85 & 44.95 & 2.12 & 94.16 & 53.19 & 2.87 & 92.22 & 40.00 & 4.54 \\
40 & 0.05 & 92.80 & 38.76 & 1.48 & 94.62 & 47.43 & 5.27 & 92.11 & 35.33 & 7.60 \\
40 & 0.10 & 92.65 & 33.90 & 5.61 & 94.80 & 42.43 & 8.67 & 92.56 & 31.24 & 11.62 \\
50 & 0.00 & 93.05 & 53.14 & 0.99 & 92.75 & 62.57 & 2.55 & 92.35 & 47.40 & 4.88 \\
50 & 0.05 & 93.00 & 47.19 & 1.81 & 92.48 & 56.39 & 3.94 & 93.37 & 42.52 & 6.60 \\
50 & 0.10 & 94.18 & 40.00 & 5.47 & 93.05 & 49.03 & 7.93 & 93.58 & 36.53 & 11.65 \\
\bottomrule
\end{tabular}}
\end{table}

\paragraph{Traffic concentration.}
We draw endpoints uniformly within groups (Figure~\ref{fig:network-topologies}), excluding the source when drawing the destination. Table~\ref{tab:concentration-sensitivity} uses one palette per network and $N$ across levels and replicates. For ABILENE, POLSKA, and ATLANTA, incident and peripheral link counts are $(12,24,22)$ and $(18,12,22)$, respectively. We count links between centers once. Group references multiply these counts by the largest palette size ($15$, $8$, or $10$, respectively).
\begin{table}[htbp]
\centering\footnotesize
\caption{Traffic concentration ($700$ scenarios). Inc.\ and Periph.\ give capacity on links incident to centers and on peripheral links as percentages of their respective group references.}\label{tab:concentration-sensitivity}\label{tab:center-usage}
\setlength{\tabcolsep}{3.1pt}
\renewcommand{\arraystretch}{0.91}
\scalebox{0.96}{%
\begin{tabular}{@{}rr rrrrr rrrrr rrrrr@{}}
\toprule
 & & \multicolumn{5}{c}{ABILENE} & \multicolumn{5}{c}{POLSKA} & \multicolumn{5}{c}{ATLANTA} \\
\cmidrule(lr){3-7}\cmidrule(lr){8-12}\cmidrule(lr){13-17}
$N$ & $c$ & Rel. & Usage & Gap & Inc. & Periph. & Rel. & Usage & Gap & Inc. & Periph. & Rel. & Usage & Gap & Inc. & Periph. \\
\midrule
30 & 0.5 & 94.06 & 34.27 & 2.97 & 41.00 & 29.78 & 93.05 & 41.94 & 3.48 & 43.85 & 38.13 & 91.27 & 33.55 & 6.91 & 39.18 & 27.91 \\
30 & 0.7 & 94.38 & 33.91 & 3.14 & 46.56 & 25.48 & 92.85 & 41.46 & 4.35 & 46.56 & 31.25 & 94.02 & 31.14 & 7.73 & 41.45 & 20.82 \\
30 & 0.9 & 93.62 & 32.62 & 4.22 & 50.44 & 20.74 & 93.77 & 38.68 & 3.58 & 48.75 & 18.54 & 93.42 & 26.27 & 7.61 & 39.73 & 12.82 \\
40 & 0.5 & 92.72 & 42.04 & 1.80 & 50.00 & 36.74 & 92.71 & 51.94 & 2.54 & 52.92 & 50.00 & 92.43 & 41.45 & 6.91 & 48.91 & 34.00 \\
40 & 0.7 & 94.33 & 42.31 & 2.83 & 58.22 & 31.70 & 93.09 & 50.76 & 3.69 & 57.40 & 37.50 & 91.30 & 37.73 & 8.31 & 51.27 & 24.18 \\
40 & 0.9 & 93.41 & 41.07 & 4.32 & 63.78 & 25.93 & 93.81 & 48.06 & 3.32 & 60.00 & 24.17 & 94.05 & 32.91 & 8.96 & 49.27 & 16.55 \\
50 & 0.5 & 92.69 & 49.96 & 1.69 & 59.89 & 43.33 & 92.91 & 61.46 & 2.71 & 63.54 & 57.29 & 93.02 & 48.91 & 6.97 & 59.09 & 38.73 \\
50 & 0.7 & 92.06 & 49.87 & 2.58 & 69.33 & 36.89 & 92.32 & 59.93 & 3.36 & 68.96 & 41.88 & 93.60 & 44.68 & 7.83 & 60.00 & 29.36 \\
50 & 0.9 & 93.94 & 49.51 & 4.76 & 76.22 & 31.70 & 93.95 & 58.33 & 3.09 & 71.35 & 32.29 & 92.30 & 39.32 & 8.63 & 59.45 & 19.18 \\
\bottomrule
\end{tabular}}
\end{table}
\end{APPENDICES}
\clearpage
\endgroup
\end{document}